\PassOptionsToPackage{dvipsnames}{xcolor}
\documentclass[10pt,a4paper,twoside]{amsart}
\usepackage{a4}
\usepackage[english]{babel}
\usepackage[utf8]{inputenc}
\usepackage[T1]{fontenc}

\usepackage[a4paper,top=3cm,bottom=3cm,left=3cm,right=3cm,marginparwidth=1.75cm]{geometry}

\usepackage{amsmath,amssymb,amsfonts,amsthm}
\usepackage{graphicx}
\usepackage{enumerate}
\usepackage{float}
\usepackage{subfigure} 
\usepackage{tikz}
\usepackage{multicol}
\usepackage{comment}
\usepackage[normalem]{ulem}
\usepackage[colorinlistoftodos]{todonotes}
\usepackage[colorlinks=true, allcolors=blue]{hyperref}

\usepackage{amsfonts}
\usepackage{amscd}
\usepackage{amstext}
\usepackage{amssymb,latexsym}
\usepackage{epsfig}
\usepackage{color}
\usepackage{subfigure}
\usepackage{graphicx}
\usepackage{epstopdf}
\usepackage{pstricks-add}
\usepackage{pstricks}
\usepackage{pst-all}
\usepackage{multicol}
\usepackage{booktabs}
\usepackage{multirow}
\usepackage{amscd}
\usepackage{epsfig}
\usepackage{amssymb,latexsym}
\usepackage{amstext}
\usepackage{amsmath}
\usepackage{pstricks-add}
\usepackage{graphicx}
\usepackage{psfrag,epsfig}
\usepackage{colortbl}

\usepackage[square,sort,comma,numbers]{natbib}
\newtheorem{theorem}{Theorem}
\newtheorem{proposition}[theorem]{Proposition}

\newtheorem{lemma}[theorem]{Lemma}
\newtheorem{definition}[theorem]{Definition}

\newcommand{\sss}{\ensuremath{\mathbb{S}}}

\newcommand{\dis}{\displaystyle}

\title[Global dynamics of a modified Wei system]
{Global dynamics of a modified Wei system}

\author[J. Andrade, J. Llibre,  and Y.P. Mancilla-Mart\'{\i}nez ]
{Jaime Andrade$^1$, Jaume Llibre$^2$ and   Y. Paulina Mancilla-Mart\'{\i}nez$^{1}$}

\address{$^1$ Departamento de Matem\'atica, Facultad de Ciencias, Universidad del B\'io-B\'io, Casilla 5-C, Concepci\'on,
Chile. GISDA Research Group (Grupo de Investigaci\'on en Sistemas Din\'amicos y Aplicaciones)} \email{jandrade@ubiobio.cl} \email{ymartinez@ubiobio.cl}

\address{$^2$  Departament de Matem\`{a}tiques, Universitat Aut\`{o}noma de Barcelona, 08193 Bellaterra, Barcelona, Catalonia, Spain \newline Reial Acad\`emia de Ci\`encies i Arts de Barcelona, La Rambla 115, 08002, Barcelona, Catalonia, Spain}
\email{jaume.llibre@uab.cat}


\begin{document}

\maketitle

\begin{abstract}
In this paper we investigate a modified version of the Wei system, a three-dimensional quadratic differential system originally introduced as a slight alteration of the classical Sprott D system. The proposed system preserves the quadratic structure but replaces the coupling in the second equation from $cx$ to $cy$, which significantly changes its geometric and dynamical properties. We determine all invariant surfaces of degree two, all its polynomial first integrals of degree two, and all its Darboux invariants of the form $f(x,y,z) e^{-kt}$ with $f$ a polynomial of degree two and $k \in \mathbb{R}$, together with their corresponding cofactors. We then study the dynamics of the system under the parameter conditions that guarantee the existence of such invariants and first integrals. Furthermore, by using the Poincar\'e compactification in $\mathbb{R}^3$, we analyze the global behavior at infinity.
\end{abstract}

\section{Introduction and statement of the main results}

The study of simple three-dimensional quadratic differential systems provides valuable insights into the mechanisms that generate complex behaviors such as chaos, multistability, and hidden attractors. A classical family was introduced by Sprott in 1994, who identified 19 minimal chaotic flows with quadratic nonlinearities, among which the so-called \emph{Sprott D system} \eqref{sprottD} stands out as a benchmark example \cite{Sprott1994}.
\begin{equation}\label{sprottD}
    \dot{x} = -y, \quad \dot{y} = x+z, \quad \dot{z} = 3y^2+xz,
\end{equation}

Building on these ideas Wei proposed in 2011 the system 
\begin{equation}\label{weioriginal}
    \dot{x} = -y, \quad \dot{y} = c x + z, \quad \dot{z} = a y^2 + x z - b,
\end{equation}
with parameters $a, b, c \in \mathbb{R}$, introducing a system that does not have finite equilibria when $b\neq 0$, thus opening the door to the study of hidden attractors and more intricate dynamical phenomena \cite{WEI2011}.
Related studies on chaotic systems with hidden attractors, multistability,
quadratic chaotic systems, and unconventional equilibrium structures can be
found in \cite{YangWeiChen2010,Wang2021}.

Motivated from the Sprott D system \eqref{sprottD} and the Wei system \eqref{weioriginal}  we study in this article a closely related system where the coupling in the second equation is slightly modified to depend on $y$ instead of $x$:
\begin{equation}\label{ec1}
   \dot{x}= -y, \quad \dot{y}= c y + z, \quad \dot{z}= a y^2 + x z - b.
\end{equation}
This small structural change preserves the quadratic character of the vector field but leads to significantly different geometric and dynamical properties, which makes it an interesting object of study in its own right.

The main goal of this work is to give a complete classification of all possible quadratic polynomial invariant surfaces $F(x,y,z)=0$ of system \eqref{ec1}, and to use this information to describe its global dynamics. This includes both the behavior in the finite region and at infinity, for which we apply the Poincar\'e compactification technique.

Considering the vector field
$X(x,y,z)=(-y,cy+z, ay^2+xz-b)$ of system~\eqref{ec1},
we say that the algebraic surface defined by $F(x,y,z)=0$ is invariant under the flow of~\eqref{ec1} if the polynomial function $F$ satisfies
\begin{equation}\label{invariant}
    X(x,y,z)\cdot\nabla F(x,y,z)=K(x,y,z)F(x,y,z),
\end{equation}
where $K$ is a polynomial of degree at most $1$, called the \emph{cofactor} of $F$.
In this case the vector field $X$ is tangent to the surface $F=0$ at every point, and hence trajectories starting on $F=0$ remain on $F=0$ for all time.

Equation~\eqref{invariant} provides a unified framework for describing several types of invariants associated with system~\eqref{ec1}, depending on the form of the cofactor $K$.
In particular, a polynomial function $F:\mathbb{R}^3\to\mathbb{R}$ is called a \emph{polynomial first integral} if $F$ is constant along the trajectories of the system, that is, if $X\cdot\nabla F\equiv 0$.
Moreover, a function of the form $I(x,y,z,t)=F(x,y,z)e^{-kt}$ is called a \emph{Darboux invariant} if it is constant along the trajectories.

Depending on the cofactor $K$, the function $F$ defines the following types of invariant objects:
\begin{enumerate}
    \item[(i)] If $K(x,y,z)=0$, then $F$ is a polynomial first integral.
    \item[(ii)] If $K(x,y,z)=k\neq 0$, then $I=e^{-kt}F$ is a Darboux invariant.
    \item[(iii)] If $K(x,y,z)$ is not constant, then the surface $F(x,y,z)=0$ is an
    invariant algebraic surface.
\end{enumerate}

The existence of quadratic polynomial invariant surfaces is deeply connected with the qualitative theory of differential systems, as they often reveal constraints on the flow or hidden geometric structures that can simplify the analysis of the differential system (see e.g.\ \cite{Perko1991, llibre1, Llibre2006}). In some cases these invariants can be related to questions of integrability or help to reduce the system's dimension, allowing for a clearer understanding of its global phase portrait. The invariant algebraic surfaces and Darboux invariants provide valuable information on how solutions evolve and interact with these geometric structures.

Related classifications of invariant algebraic surfaces, Darboux invariants,
and first integrals for three-dimensional polynomial differential systems
can be found in \cite{diaz}.

In this paper we use the information provided by these invariants to analyze the dynamics of the differential system \eqref{ec1}. Additionally, by employing the Poincar\'e compactification we study its dynamics in a neighborhood of the infinity, completing a global qualitative description of the dynamics of the differential system.

Our first result provides a complete classification of all quadratic polynomial first integrals, Darboux invariants, and invariant algebraic surfaces of differential system~\eqref{ec1}. This classification constitutes the basis for the global dynamical analysis developed in the subsequent sections.

\begin{theorem}\label{teotabla}
System \eqref{ec1} can admit, depending on the parameters, one polynomial first integral, one Darboux invariant, and up to three invariant algebraic surfaces of degree two. These are shown in Table \ref{tab1}
\end{theorem}

\begin{table}[h!]
    \centering
    \begin{tabular}{|c|c|c| c|}
\hline
       Condition  $(a,b,c)$ & $F_j=0$  & $K_j$ & Type \\ \hline
           $(-1,0,c)$ & $F_1=cx^2+2xy-2z$ & $K_1=0$ & First integral \\ \hline
        $(-1,b,c)$ & $F_2=b-c^2y+cxy-cz$ & $K_2=c$ & Darboux invariant \\ \hline
       $(0,0,c)$ & $F_3=z^2$  & $K_3=2x$ & Invariant surface\\  \hline 
        $(1/2,0,c)$& $F_4^c=y^2+2xz-4cz$ & $K_4=x$ & Invariant surface\\ \hline
          $(1/2,b,0)$& $F_4^b=y^2+2xz-2b$ & $K_4=x$ & Invariant surface\\ \hline
    \end{tabular}
    \caption{First integral, Darboux invariant and invariant algebraic surfaces of the differential system \eqref{ec1}.}
    \label{tab1}
\end{table}

The next result describes the behavior of the differential system~\eqref{ec1} at infinity by means of the Poincar\'e compactification in $\mathbb{R}^3$. This analysis determines all possible phase portraits on the infinite sphere.

\begin{figure}[h!]
 \centering
\includegraphics[scale=0.8]{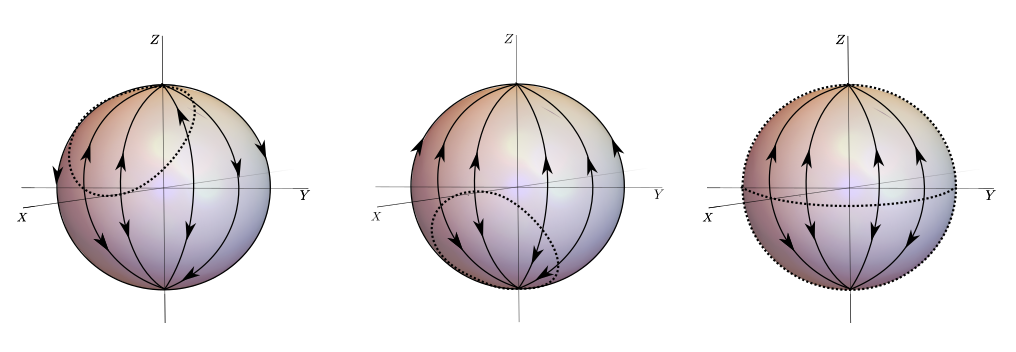}
\includegraphics[scale=0.8]{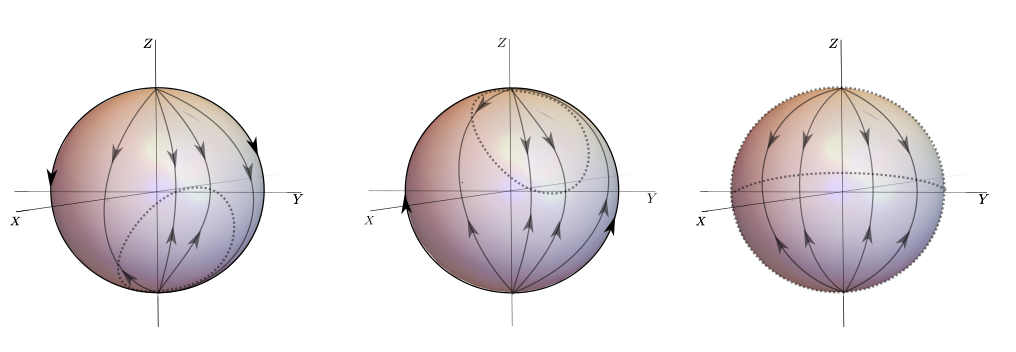}
\caption{Phase portraits at the infinite sphere of the differential system \eqref{ec1} . 
Top: orbits lying on the side of the sphere with $x\geq 0$, i.e., those visible when viewing the sphere from the front. 
Bottom: orbits with $x\leq 0$, corresponding to the back side of the sphere.
(a) Left: $a<0$, Center: $a>0$, Right: $a=0$.}\label{finf}.
\end{figure}

\begin{theorem}\label{teorema1}
    The phase portraits of the infinite sphere of the differential system \eqref{ec1} are described in Figure $\ref{finf}$.
\end{theorem}

When the differential system~\eqref{ec1} admits a polynomial first integral, its dynamics can be reduced to invariant level surfaces. The following result describes the global phase portraits on these levels.

\begin{figure}[h!]
 \centering
\subfigure[ $c\: h>0$]{\includegraphics[scale=0.115]{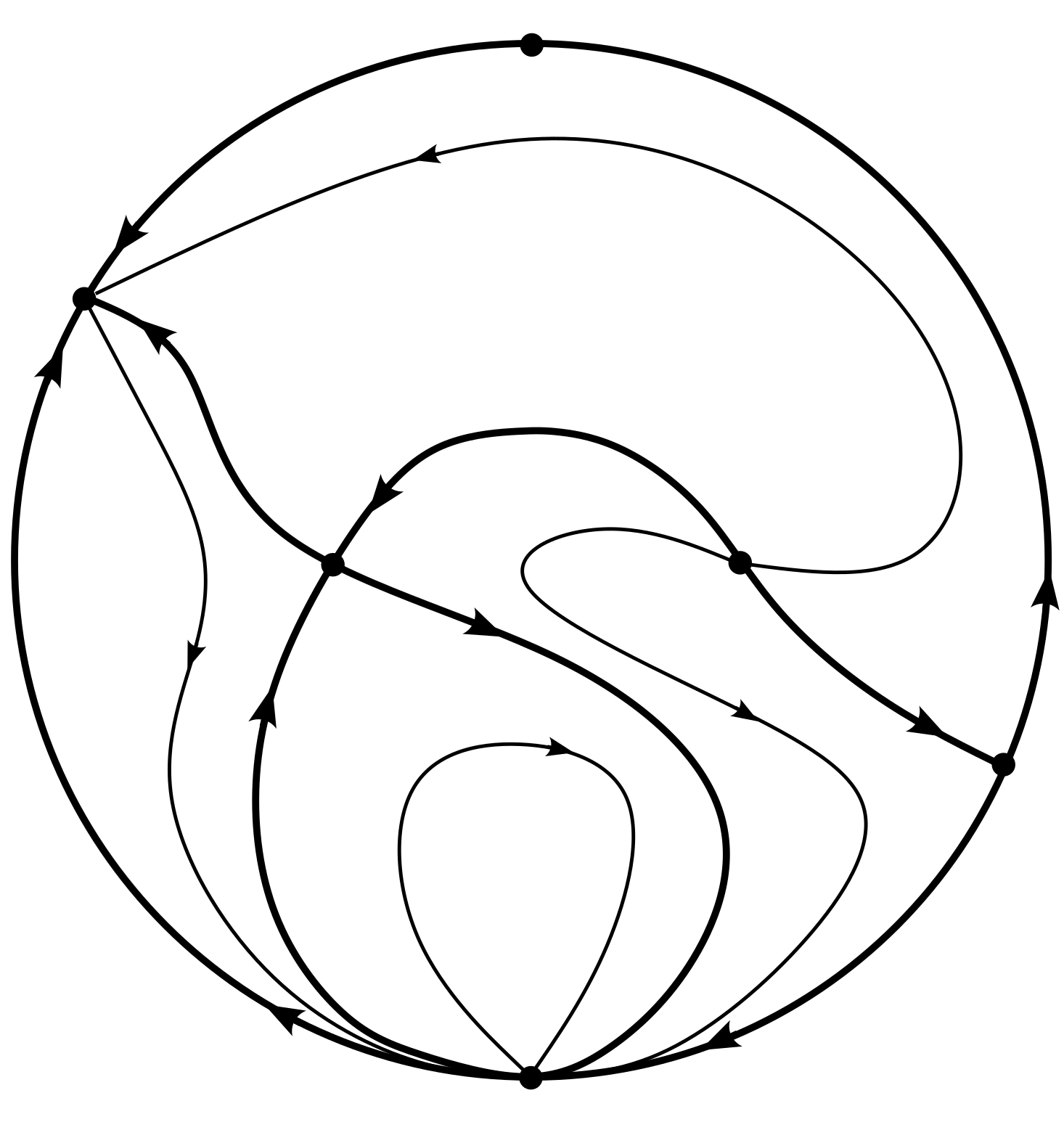}}
\subfigure[$c\: h<0$; or  $ c=0$, $ h\neq 0$; ]{\includegraphics[scale=0.2]{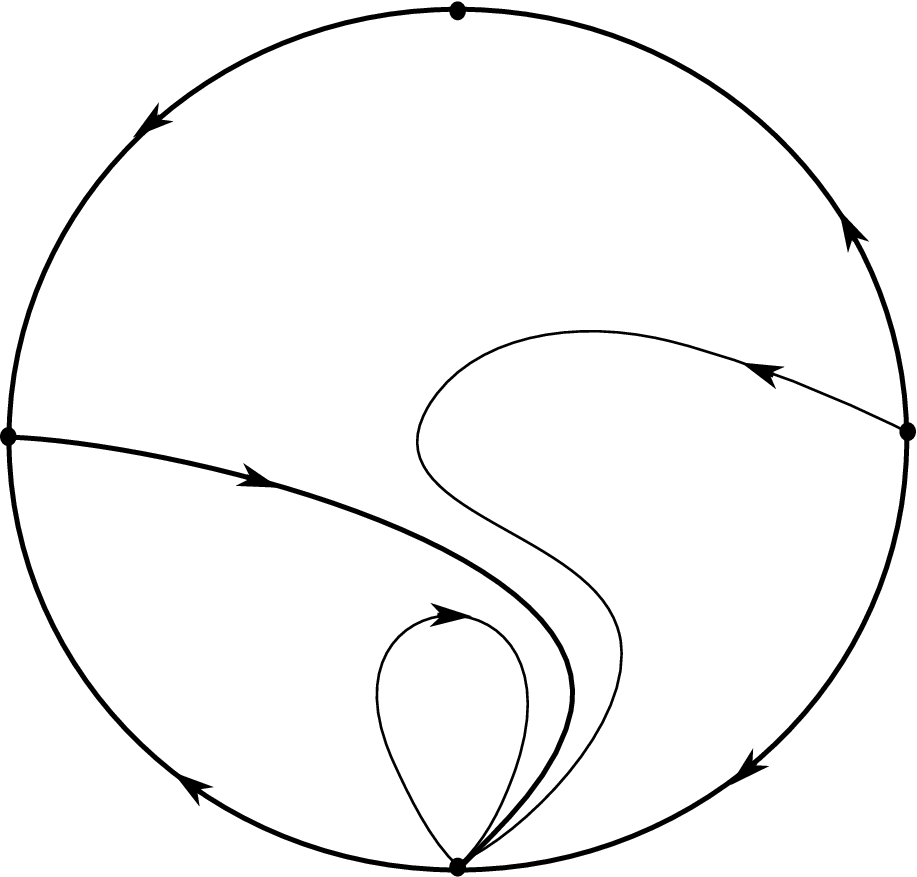}}
\subfigure[ $h=0, c\neq 0$]{\includegraphics[scale=0.2]{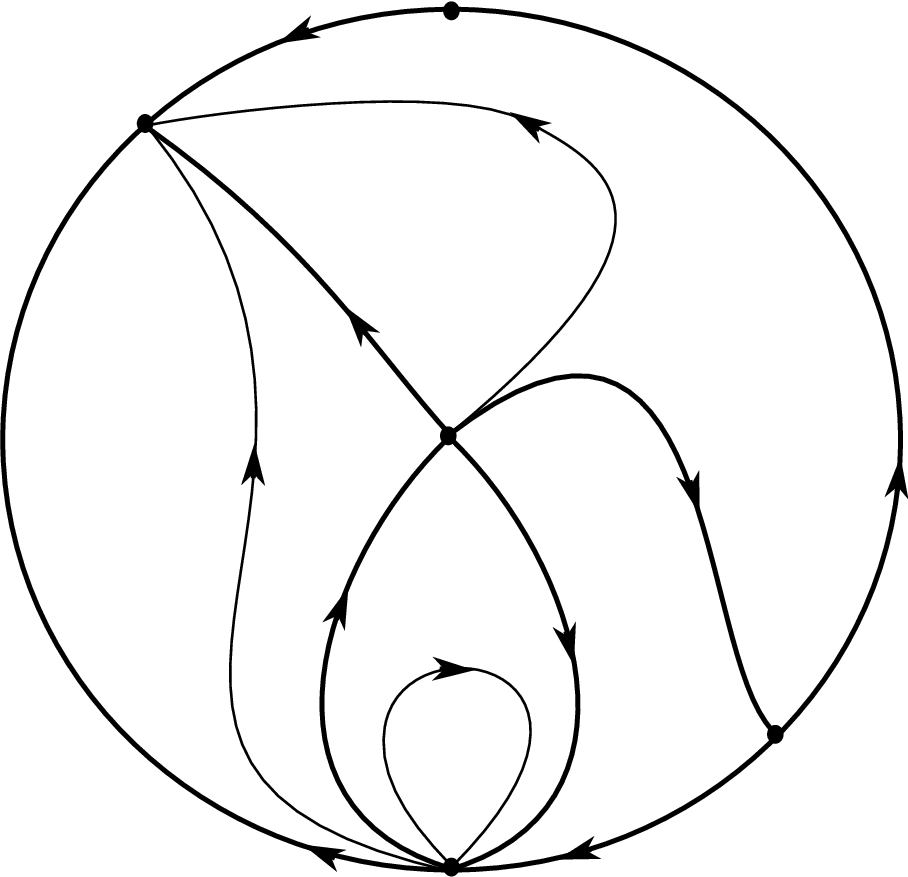}}
\subfigure[ $c=h=0$]{\includegraphics[scale=0.2]{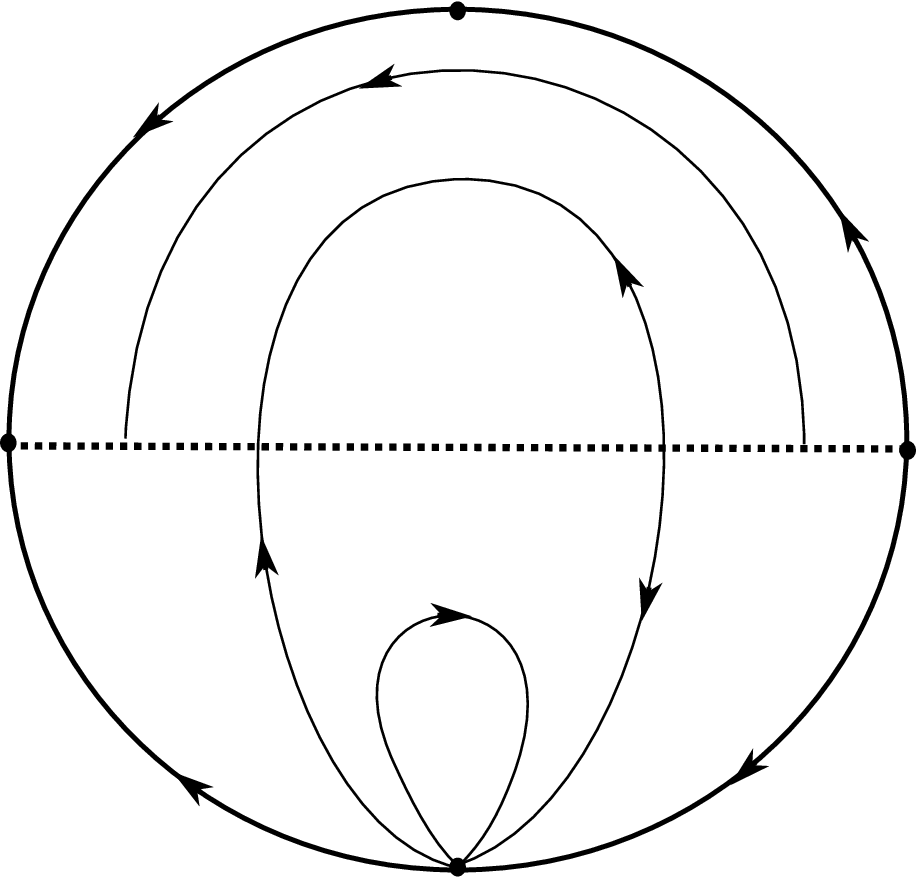}}
 \caption{Phase portraits in the Poincar\'e disc of the differential system \eqref{ec1} for $(a,b)=(-1,0)$ on the energy level $cx^2+2xy-2z=h$. 
 }\label{fglobalconintegral1}.
\end{figure}

\begin{theorem}\label{teoppconintegral}
    The phase portraits in the Poincar\'e disc of the differential system \eqref{ec1} with $(a,b)=(-1,0)$ on the energy level $cx^2+2xy-2z=h$ are topologically equivalent to one of the phase portraits shown in Figure $\ref{fglobalconintegral1}$.
\end{theorem}

In the presence of a Darboux invariant,  the differential system~\eqref{ec1} exhibits a different global organization of the flow. The next theorem describes the dynamics on the Poincar\'e ball.

\begin{figure}[h!]
 \centering
\includegraphics[scale=0.2]{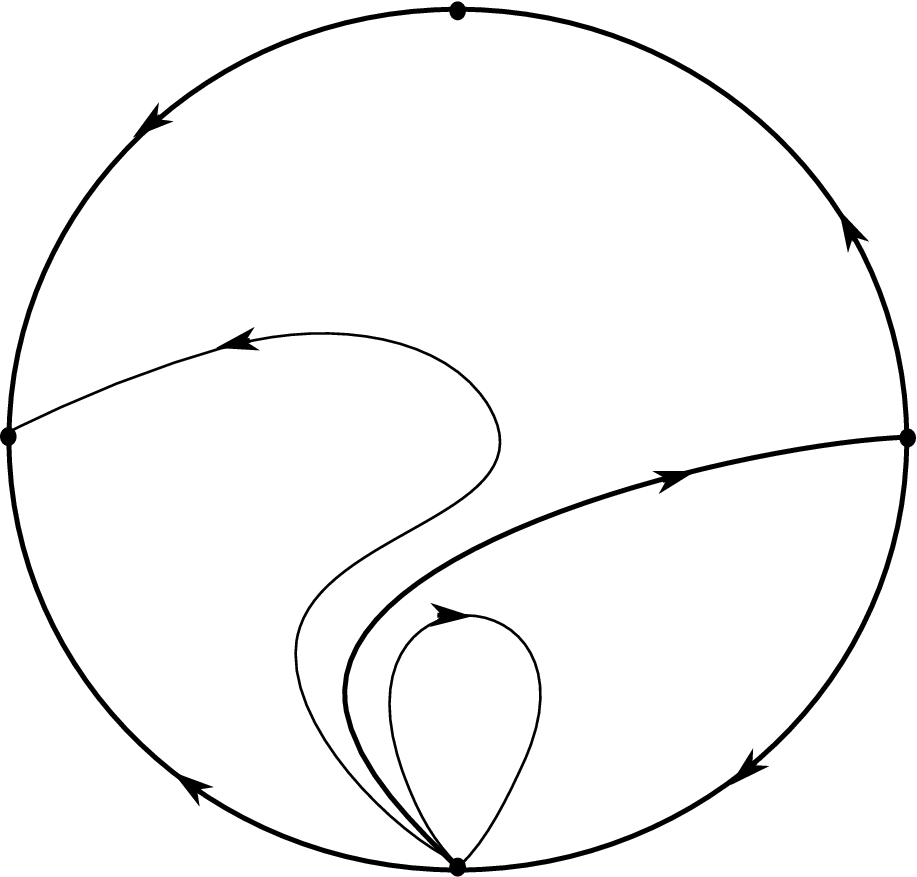}  \qquad
\includegraphics[scale=0.2]{fglobalc0.eps}
\caption{Phase portraits in the Poincar\'e disc of the differential system \eqref{ec1} on the invariant surface $F_2=0$.  Left: $bc>0$, Right: $bc<0$.}\label{graficof2}
\end{figure}

\begin{theorem}\label{teoppconf2}
    The phase portrait in the Poincar\'e disc of the differential system \eqref{ec1} with $a=-1$ and $bc\neq 0$ on the invariant surface $F_2=0$ is topologically equivalent to one shown in Figure $\ref{graficof2}$. Furthemore,  let $p\in \mathbb{R}^3\setminus\{F_2=0\}$, and $\phi_t(p)$ solution of the differential system  \eqref{ec1}  such that $\phi_0(p)=0$. Then the following statements hold.
\begin{enumerate}
    \item[a)] If $c>0$:
the $\alpha$-limit of $\phi_t(p)$  is one of the attractors located at $(0,0,1)$ or $(0,0,-1)$ on the infinite sphere (see Theorem $\ref{teorema1} $ considering $a=-1$). 
   The $\omega$-limit of $\phi_t(p)$  is one of the equilibrium points at infinity of the invariant surface $F_2=0$.
 \item[b)] if $c<0$:
  the $\alpha$-limit of $\phi_t(p)$  is one of the equilibrium points at the infinity of the invariant surface $F_2=0$.  The $\omega$-limit of $\phi_t(p)$  is one of the attractors located at the infinite equilibria $(0,0,1)$ or $(0,0,-1)$.
\end{enumerate}    
\end{theorem}

Finally we analyze the dynamics of the differential system~\eqref{ec1} on the invariant algebraic surfaces that are neither associated with first integrals nor with Darboux invariants. The corresponding global behavior is summarized in the following theorem.

\begin{figure}[h!]
\centering
\subfigure[$c<0$]{\includegraphics[scale=0.13]{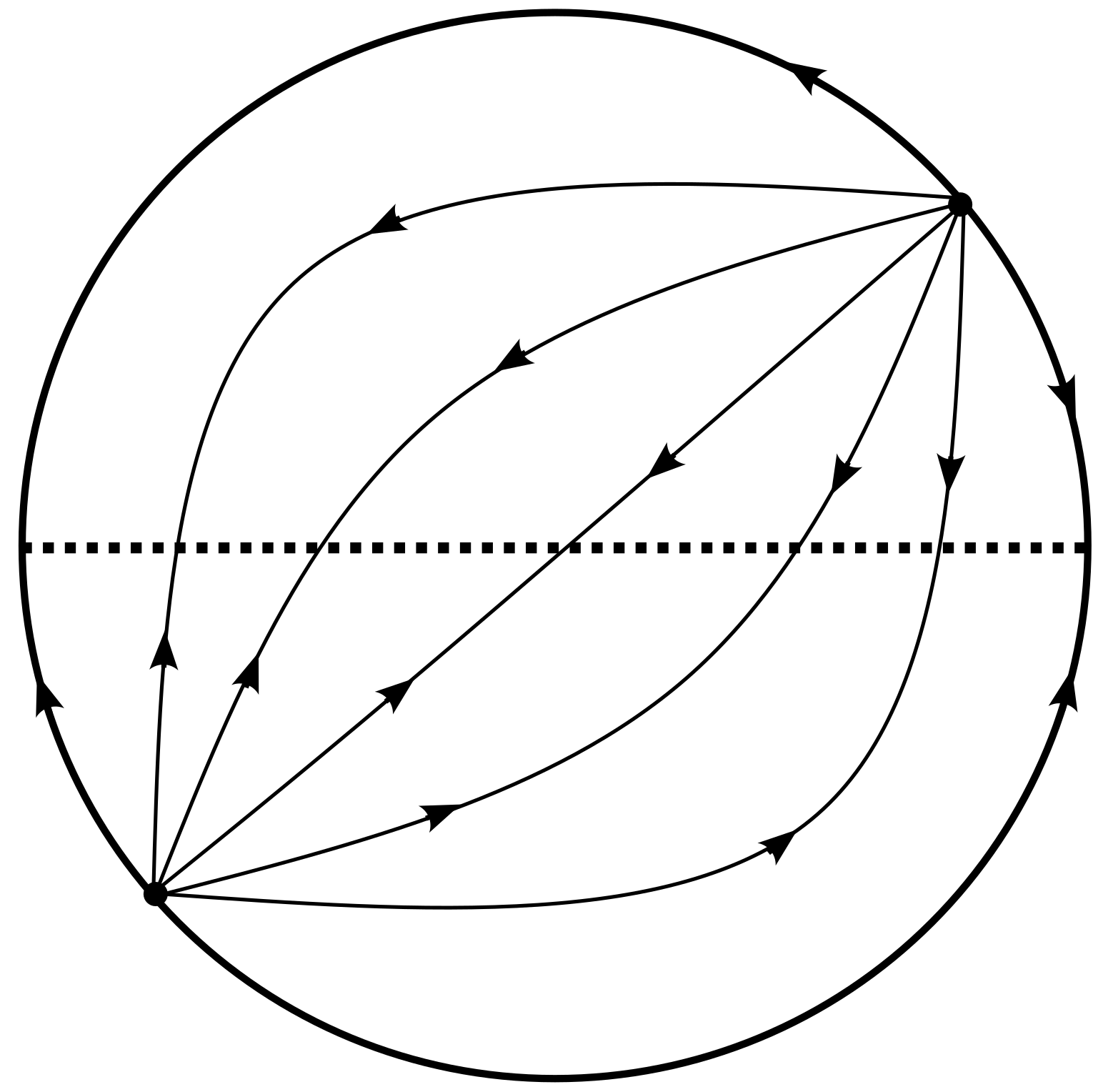}}  \qquad
\subfigure[$c>0$]{\includegraphics[scale=0.16]{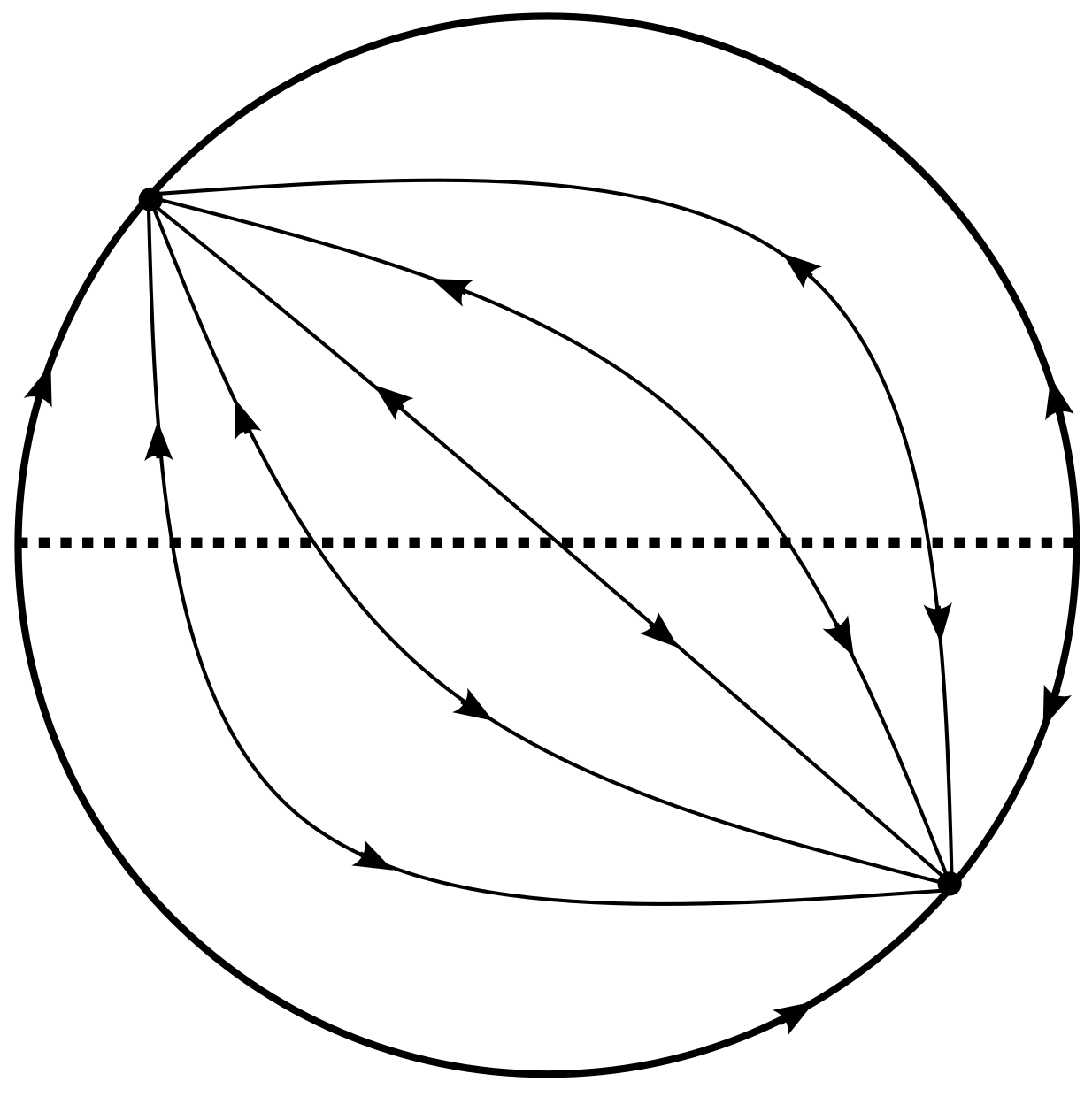}} 
\caption{Phase portraits of the differential system \eqref{ec1} with $a=b=0$ in the Poincar\'e disc restricted to the invariant plane $z=0$.} \label{F30=0}
\end{figure}

\begin{figure}[h!]
 \centering
\subfigure[$b=0, c^2>0$]{\includegraphics[width=4cm]{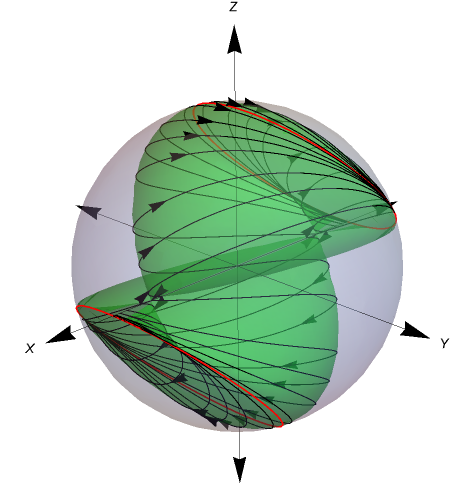} }
\subfigure[$b>0, c=0$]{\includegraphics[width=4.5cm]{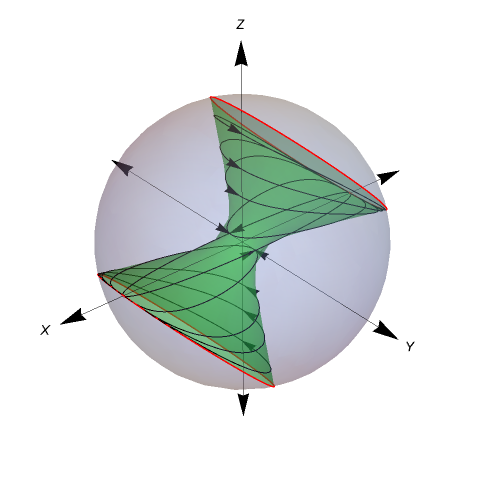} }\\
\subfigure[$b<0, c=0$]{\includegraphics[width=4.5cm]{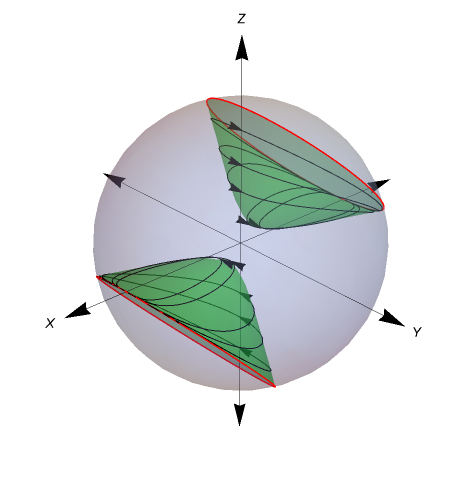} }
\subfigure[$b=0, c=0$]{\includegraphics[width=4.5cm]{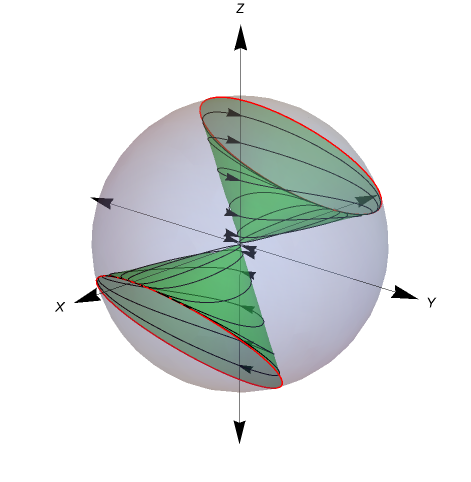} }
\caption{Orbits over invariant surfaces $F_4^b=0$ and $F_4^c=0$ inside the Poincaré ball for different values of the parameters $b$ and $c$.}\label{curv_int}
\end{figure}

\begin{theorem}\label{thm:F3F4}
Consider the differential system~\eqref{ec1}.
\begin{enumerate}
\item[(a)] If $a=b=0$, then the plane $F_3=z^2=0$ is invariant and the restriction of the differential system $\eqref{ec1}$ to this plane reduces to a planar system whose global phase portrait in the Poincar\'e disc is topologically equivalent to the one shown in Figure $\ref{F30=0}$.
\item[(b)] If $a=\tfrac12$ and $bc=0$, then the quadratic surface $F_4=0$ is invariant. The global dynamics of system~\eqref{ec1} restricted to this surface is topologically equivalent to one of the phase portraits shown in Figure $\ref{curv_int}$.
\end{enumerate}
\end{theorem}
In the both cases of Theorem \ref{thm:F3F4} the dynamics on the invariant algebraic surfaces is consistent with the behavior at infinity described in Theorem~\ref{teorema1}.

In Section \ref{sprel} we describe the Poincaré compactification of $\mathbb{R}^2$ and $\mathbb{R}^3$, and provide two useful results on the Darboux invariants and the invariant algebraic surfaces, we also recall basic results of the normally hyperbolic theory.
Theorem \ref{teotabla} is proved in Section \ref{secdemoteotabla}, while Theorem \ref{teorema1} is proved in Section \ref{sinfinito}.
In Section \ref{sf1} we study the differential system \eqref{ec1} under the existence of a first integral.
The case in which the differential system \eqref{ec1} admits a Darboux invariant is analyzed in Section \ref{sf2}.
Finally, in Section~\ref{sf3f4} we prove Theorem~\ref{thm:F3F4}, which describes the global dynamics of system~\eqref{ec1} on its invariant algebraic surfaces.

\section{Preliminaries}\label{sprel}

\subsection{The Poincar\'e compactification of $\mathbb{R}^2$}\label{sr2}

The Poincar\'e compactification provides a classical framework for analysing the behavior of planar polynomial differential systems near infinity.

Let $\mathcal{X}=(P,Q)$ be a polynomial vector field of degree $d$ and consider the unit sphere in $\mathbb{R}^3$ defined by
\[
\sss ^2 = \{(y_1, y_2, y_3) \in \mathbb{R}^3 : y_1^2 + y_2^2 + y_3^2 = 1\}
\]

Let $\pi_0$ denote the tangent plane to $\sss^2$ at $(0,0,1)$, then we identify the plane $\pi_0$ with $\mathbb{R}^2$. Consider the central projection $\hat{P} : \mathbb{R}^2 \to \sss^2$, which maps the point $(x,y,1) \in \pi_0$ to the two intersection points of the straight line passing through $(x,y,1)$ and the origin $(0,0,0)$ with the sphere $\sss^2$. Then $\sss^1 = \{y \in \sss^2 : y_3 = 0\}$ corresponds to the infinity of $\mathbb{R}^2$. Thus the differential $D f$ maps the vector field in $\mathbb{R}^2$ to a vector field $\mathcal{X}'$ defined in $\sss^2 \setminus \sss^1$. This new vector field $\mathcal{X}'$ consists of two symmetric copies of $\mathcal{X}$ with respect to the origin of coordinates.

We now multiply the vector field $\mathcal{X}'$ by $y_3^d$, obtaining a vector field $p(X)$ defined on the entire sphere $\sss^2$. This procedure is known as the \textit{Poincar\'e compactification}. Moreover the dynamics of $p(\mathcal{X})$ in a neighborhood of the equator $\sss^1$ corresponds to the dynamics of $\mathcal{X}$ near the infinity.
Since $\sss^2$ is a curved manifold we shall use local charts on the surface of $\sss^2$ to facilitate computations. More precisely, we map the surface of $\sss^2$ into a group of local charts $(U_i, \phi_i)$ and $(V_i, \psi_i)$ that are identical to $\mathbb{R}^2$ for $i=1,2,3$, where
\[
U_i = \{ (y_1, y_2, y_3) \in \sss^2 : y_i > 0\}, \quad 
V_i = \{ (y_1, y_2, y_3) \in \sss^2 : y_i < 0\},
\]
\[
\phi_i (y_1, y_2, y_3) = \psi_i(y_1, y_2, y_3) = \left( \frac{y_j}{y_i}, \frac{y_k}{y_i} \right), 
\quad \text{with } j < k, j,k \neq i.
\]

The expressions of $p(X)$ in the local charts $(U_1, \phi_1)$, $(U_2, \phi_2)$ and $(U_3, \phi_3)$ are
$$\begin{array}{lll}
\dot{u}& = v^d \left[ -u P\!\left(\dis\frac{1}{v}, \dis\frac{u}{v}\right) + Q\!\left(\dis\frac{1}{v},\dis \frac{u}{v}\right) \right], 
\quad &\dot{v} = -v^{d+1} P\!\left(\dis\frac{1}{v},\dis \frac{u}{v}\right),\\ [1pc]
\dot{u}& = v^d \left[ P\!\left(\dis\frac{u}{v}, \dis\frac{1}{v}\right) - u Q\!\left(\dis\frac{u}{v}, \dis\frac{1}{v}\right) \right], 
\quad &\dot{v} = -v^{d+1} Q\!\left(\dis\frac{u}{v},\dis \frac{1}{v}\right),\\ [1pc]
\dot{u}& = P(u,v), \quad &\dot{v} = Q(u,v),
\end{array}$$
respectively. In each local chart $(V_i, \psi_i)$, the expression of the vector field $p(X)$ coincides with that in $(U_i, \phi_i)$ multiplied by $(-1)^{d-1}$ for $i=1,2,3$. Moreover, the straight line $v=0$ in the local charts $U_1, U_2, V_1, V_2$ corresponds to the equator $\sss^1$ of $\sss^2$, i.e. to the infinity of $\mathbb{R}^2$.

An \textit{infinite equilibrium} of the vector field $X$ is an equilibrium point of $p(X)$ in $\sss^1$. Moreover, if $y$ is an equilibrium in $\sss^1$, then $-y$ is also an equilibrium. When the degree $d$ of $X$ is odd, these two equilibria exhibit the same stability, and if $d$ is even they have opposite stability. Owing to the symmetry of $p(X)$ on the sphere $\sss^2$, it suffices to analyze the equilibria at infinity in the chart $(U_1, \phi_1)$, and to verify whether the origin of chart $(U_2, \phi_2)$ is also an equilibrium.

Since the integral curves in $\sss^2$ are symmetric with respect to the origin, it is sufficient to study the flow of $p(X)$ restricted to the closed northern hemisphere, i.e. the region where $y_3 \ge 0$. Projecting this part of $\sss^2$ onto the plane $y_3 = 0$ via the map $\pi : (y_1,y_2,y_3) \mapsto (y_1,y_2,0)$ yields the so-called \textit{Poincar\'e disc} $\mathbb{D}$.

For more details on the Poincar\'e compactification see Chapter 5 of \cite{llibre1}.

\subsection{The Poincar\'e compactification of $\mathbb{R}^3$}

In this section we introduce the Poincaré compactification for the three-dimensional polynomial vector fields. For more details see \cite{cimallibre}.

We consider the three-dimensional unit sphere  $\mathbb{S}^3=\{\mathbf{y}=(y_1,y_2,y_3,y_4)\in \mathbb{R}^4: y_1^2+y_2^2+y_3^2+y_4^2=1\}$ and define the sets: $H^{\pm}:=\{\mathbf{y}=(y_1,y_2,y_3,y_4)\in \mathbb{S}^3:\, \pm y_4>0\}$ and $\mathbb{S}^2:=\{\mathbf{y}=(y_1,y_2,y_3,y_4)\in \mathbb{S}^3:\, y_4=0\}$. Identifying $\mathbb{R}^3$  with the hyperplane $\mathbb{P}:=\{(x,y,z,1)\in\mathbb{R}^4:\ x,y,z\in\mathbb{R}\},$ which is the tangent space to the Poincaré sphere $\mathbb{S}^3$ at the north pole $N=(0,0,0,1)$. We can define the central projection from $\mathbb{R}^3$ to $\mathbb{S}^3\setminus \mathbb{S}^2$ explicitly through the maps $\pi^{\pm}:\, \mathbb{P} \to H^{\pm}$ defined as
\[
\pi^{\pm}(\mathbf{x})=
\frac{\pm(x,y,z,1)}{\Delta},
\qquad
\Delta=\sqrt{1+x^2+y^2+z^2},
\]
where $\mathbf{x}=(x,y,z)\in\mathbb{R}^3$.

Note that the infinity of $\mathbb{R}^3$ can be identified with the $2$-dimensional sphere $\mathbb{S}^2$. On the other hand, the sphere $\mathbb{S}^3$ can be covered by the charts $(U_i,\phi_i)$ and $(V_i,\psi_i)$ for $i=1,2,3,4$, where
$$ \begin{array}{llll}
 &U_{i}=\{(y_1,y_2,y_3,y_4)\in\mathbb{S}^3:\,  y_i>0 \},   & V_{i}=\{(y_1,y_2,y_3,y_4)\in\mathbb{S}^3:\,  y_i<0 \},\\[1pc]
&\phi_1(y_1,y_2,y_3,y_4)=\dfrac{(y_2,y_3,y_4)}{y_1}=(u,v,w), 
&\phi_2(y_1,y_2,y_3,y_4)=\dfrac{(y_1,y_3,y_4)}{y_2}=(u,v,w),\\[1pc]
&\phi_3(y_1,y_2,y_3,y_4)=\dfrac{(y_1,y_2,y_4)}{y_3}=(u,v,w),  
&\phi_4(y_1,y_2,y_3,y_4)=\dfrac{(y_1,y_2,y_3)}{y_4}=(u,v,w). \\ 
 \end{array}$$

Now we consider
$\mathcal{Y}=(P,Q,R)$ a polynomial vector field of degree $d$.

The expressions of $p(\mathcal{Y})$ in the local charts $(U_1, \phi_1)$, $(U_2, \phi_2)$, $(U_3, \phi_3)$ and $(U_4, \phi_4)$ are
\begin{align*}
    (U_1,\phi_1): &\quad (\dot{u}, \dot{v}, \dot{w}) = w^d (-uP + Q, -vP + R, -wP),\\
    (U_2,\phi_2): &\quad (\dot{u}, \dot{v}, \dot{w}) = w^d (-uQ + P, -vQ + R, -wQ),\\
    (U_3,\phi_3): &\quad (\dot{u}, \dot{v}, \dot{w}) = w^d (-uR + P, -vR + Q, -wR),\\
    (U_4,\phi_4): &\quad (\dot{u}, \dot{v}, \dot{w}) =  (P, Q , R), \\
\end{align*}
In each local chart $(U_i,\phi_i)$ the polynomials $P,Q,R$ are evaluated at the
corresponding local coordinates induced by the change of variables $\phi_i$,
that is,
$$
\begin{array}{lll} 
(U_1):&\ (x,y,z)=\left(\dis\frac{1}{u},\dis\frac{v}{u},\dis\frac{w}{u}\right), \qquad
(U_2):&\ (x,y,z)=\left(\dis \frac{u}{v},\dis\frac{1}{v},\dis\frac{w}{v}\right), \\ [1pc]
(U_3):&\ (x,y,z)=\left(\dis \frac{u}{w},\dis\frac{v}{w},\dis\frac{1}{w}\right),\qquad
(U_4):&\ (x,y,z)=(u,v,w).
\end{array}
$$

The expressions for the system in the local charts $(V_i,\psi_i)$ are the same as in $(U_i,\phi_i)$ multiplied by $(-1)^{d-1}$. 

Since the orbits in $\sss^3$ are symmetric with respect to the origin, it is sufficient to study the flow of  $p(\mathcal{Y})$ restricted to the closed north hemisphere. Projecting this hemisphere via the map $(y_1,y_2,y_3,y_4)\mapsto (y_1,y_2,y_3,0)$ we obtain the Poincar\'e ball $\mathbb{B}$.

\subsection{Some results on Darboux invariants and invariant algebraic surfaces.}
The following result is proved in \cite{LlO}.

\medskip

\begin{proposition}\label{Propalphaomega} Let $\mathbb{S}^2$ be the infinity sphere of the Poincar\'e ball $\mathbb{B}$ and $I(x, y, z, t) = f(x, y, z)\, e^{-kt}$ be a Darboux invariant of the differential system~\eqref{ec1}. Let $p \in \mathbb{R}^3$ and $\varphi_p(t)$ be the solution of system~\eqref{ec1} with $\varphi_p(0) = p$. Then
\begin{enumerate}
    \item Assume that $-k > 0$. Then $\omega(p)$ is contained in the closure $\overline{\{f(x, y, z) = 0\}}$ in the Poincar\'e ball $\mathbb{B}$, and $\alpha(p) \subset \{f(x, y, z) = 0\} \cap \mathbb{S}^2$.
    
    \item Assume that $-k < 0$. Then $\alpha(p)$ is contained in $\overline{\{f(x, y, z) = 0\}}$  in the Poincar\'e ball $\mathbb{B}$, and  $\omega(p) \subset \{f(x, y, z) = 0\} \cap \mathbb{S}^2$.
\end{enumerate}
\end{proposition}

The following result is proved in \cite{LlM}.

\begin{lemma}\label{lemaFinf}
Let \( F(x, y, z) = 0 \) be an algebraic surface of degree \( m \) in \( \mathbb{R}^3 \). 
The extension of this surface to the boundary of the Poincar\'e ball is contained in the surface defined by
\[
\lim_{y_4\to0}y_4^m F\left( \frac{y_1}{y_4}, \frac{y_2}{y_4}, \frac{y_3}{y_4} \right) = 0.
\]
\end{lemma}

\subsection{Normally hyperbolic theory}

We introduce some definitions and a theorem related to normally hyperbolic theory.

\begin{definition}
Let $\phi_t$ be a smooth flow on a manifold $M$ and suppose 
$C \subset M$ is a submanifold consisting entirely of equilibrium points 
for the flow. The submanifold $C$ is said to be \emph{normally hyperbolic} if the tangent bundle 
to $M$ over $C$ splits into three invariant subbundles
\[
TM|_C = TC \oplus E^s \oplus E^u,
\]
where $d\phi_t$ exponentially contracts vectors in $E^s$, exponentially expands those in $E^u$, 
and acts trivially on $TC$.
\end{definition}

For normally hyperbolic submanifolds one has the usual existence of smooth  stable and unstable manifolds together with the persistence of these invariant manifolds under small perturbations. More precisely, we have the following theorem:

\begin{theorem}\label{teonormally}
Let $C$ be a normally hyperbolic submanifold of equilibrium points for 
$\phi_t$. Then there exist smooth stable and unstable manifolds tangent 
along $C$ to $E^s \oplus TC$ and $E^u \oplus TC$ respectively. 
Furthermore, both $C$ and the stable and unstable manifolds are 
permanent under small perturbations of the flow.
\end{theorem}

For a proof of Theorem  \ref{teonormally} see \cite{HPS}.

We conclude this subsection with a simple structural observation on system~\eqref{ec1} that will be used in what follows.

\begin{proposition}\label{dynamicsNH}
The differential system~\eqref{ec1} for $b=0$ has a one-dimensional normally hyperbolic invariant manifold
\[
C=\{(x,0,0): x\in\mathbb{R},\ x\neq 0\},
\]
whose local stability type varies smoothly with the parameters $c$ and the coordinate $x_0$.
\end{proposition}

\begin{proof}
For $b=0$, every point $(x_0,0,0)\in C$ is an equilibrium of the differential system~\eqref{ec1}.
The Jacobian matrix at $(x_0,0,0)$ has eigenvalues $0$, $c$, and $x_0$.
The zero eigenvalue corresponds to the direction tangent to $C$, while the remaining two eigenvalues determine the normal dynamics.

Since normal eigenvalues are uniformly bounded away from zero for $x_0\neq 0$, the manifold $C$ is normally hyperbolic in the sense of Fenichel, except at $x_0=0$ where one eigenvalue crosses zero.
For $c>0$ and $x_0>0$, both normal eigenvalues are positive and the equilibrium on $C$ is unstable in the normal directions.
For $c<0$ and $x_0<0$, both eigenvalues are negative and the equilibrium is stable in the normal directions.
When $c\,x_0<0$, normal eigenvalues have opposite signs and the equilibrium is of saddle type, with one-dimensional stable and unstable manifolds transverse to $C$.

Therefore $C$ is a one-dimensional normally hyperbolic invariant manifold whose local stability type varies smoothly with the parameter $c$ and the coordinate $x_0$.
\end{proof}

\section{Proof of Theorem \ref{teotabla}.}\label{secdemoteotabla}
We consider 
$$F(x,y,z)=f_0 + f_1 x + f_2 y + f_3 z + f_4 x^2 + f_5 y^2 + f_6 z^2 + f_7 x y + f_8 x z + f_9 y z, $$
and $K(x,y,z)=k_0+k_1 x + k_2 y+k_3 z$, with $f_i, k_i\in \mathbb{R}$. Replacing $F$ and $K$ in \eqref{invariant} and equating the coefficients of the left and right sides of the equation, we get a system of $20$ equations and $17$ unknowns $f_i,k_i, a, b , c,$ given by

\begin{equation}\label{ecu-coef}
    \begin{array}{cc}
  \begin{array}{r}
 -b f_3-f_0 k_0=0, \\
 -b f_8-f_1 k_0-f_0 k_1=0, \\
 -b f_9+c f_2-f_2 k_0-f_0 k_2-f_1=0, \\
 -2 b f_6-f_3 k_0-f_0 k_3+f_2=0, \\
 -f_4 k_0-f_1 k_1=0, \\
 c f_7-f_7 k_0-f_2 k_1-f_1 k_2-2 f_4=0, \\
 -f_3k_1-f_8 k_0-f_1 k_3+f_3+f_7=0, \\
 a f_3+2 c f_5-f_5 k_0-f_2 k_2-f_7=0, \\
 c f_9-f_9 k_0-f_3 k_2-f_2 k_3+2 f_5-f_8=0, \\
 -f_6 k_0-f_3 k_3+f_9=0,
\end{array}   &  \begin{array}{r}
 -f_4 k_1=0, \\
 -f_7 k_1-f_4 k_2=0, \\
 -f_8 k_1-f_4 k_3+f_8=0, \\
 a f_8-f_5 k_1-f_7 k_2=0, \\
 -f_9 k_1-f_8 k_2-f_7 k_3+f_9=0, \\
 -f_6 k_1-f_8 k_3+2 f_6=0, \\
 a f_9-f_5 k_2=0, \\
 2 a f_6-f_9 k_2-f_5 k_3=0, \\
 -f_6 k_2-f_9 k_3=0, \\
 -f_6 k_3=0.
\end{array} 
\end{array}
\end{equation}

Using the algebraic manipulator Mathematica we obtain seven solutions for which $F$ is a non-constant function. The solutions are summarized in Table \ref{tablacoef}.
\begin{table}[H]
\centering
\begin{tabular}{|c|c c c|c c c c c c c c c c|c c c c|}
\hline
$N^\circ$ & $a$ & $b$ & $c$ & $f_0$ & $f_1$ & $f_2$ & $f_3$ & $f_4$ & $f_5$ & $f_6$ & $f_7$ & $f_8$ & $f_9$ & $k_0$ & $k_1$ & $k_2$ & $k_3$ \\
\hline
1 & $-1$ & $0$ & $c$ & $f_0$ & $0$ & $0$ & $f_3$ & $-\frac{c f_3}{2}$ & $0$ & $0$ & $-f_3$ & $0$ & $0$ & $0$ & $0$ & $0$ & $0$ \\
2 & $-1$ & $b$ & $k_0$ & $-\frac{b f_3}{k_0}$ & $0$ & $f_3 k_0$ & $f_3$ & $0$ & $0$ & $0$ & $-f_3$ & $0$ & $0$ & $k_0$ & $0$ & $0$ & $0$ \\
3 & $-1$ & $0$ & $0$ & $f_0$ & $0$ & $0$ & $f_3$ & $0$ & $0$ & $0$ & $-f_3$ & $0$ & $0$ & $0$ & $0$ & $0$ & $0$ \\
4 & $\frac{1}{2}$ & $b$ & $0$ & $-b f_8$ & $0$ & $0$ & $0$ & $0$ & $\frac{f_8}{2}$ & $0$ & $0$ & $f_8$ & $0$ & $0$ & $1$ & $0$ & $0$ \\
5 & $\frac{1}{2}$ & $0$ & $-\frac{f_3}{2 f_8}$ & $0$ & $0$ & $0$ & $f_3$ & $0$ & $\frac{f_8}{2}$ & $0$ & $0$ & $f_8$ & $0$ & $0$ & $1$ & $0$ & $0$ \\
6 & $0$ & $0$ & $c$ & $0$ & $0$ & $0$ & $f_3$ & $0$ & $0$ & $0$ & $0$ & $0$ & $0$ & $0$ & $1$ & $0$ & $0$ \\
7 & $0$ & $0$ & $c$ & $0$ & $0$ & $0$ & $0$ & $0$ & $0$ & $f_6$ & $0$ & $0$ & $0$ & $0$ & $2$ & $0$ & $0$ \\
\hline
\end{tabular}
\caption{Admissible solutions of system \eqref{ecu-coef}.}\label{tablacoef}
\end{table}
Substituting these solutions into the expressions for \( F \) and \( K \), we find that solutions No.~1 and 3 in Table~\ref{tablacoef} yield the first integrals \( F_1 , F_1^c\) shown in Table~\ref{teotabla}. Solution No.~2 in Table~\ref{tablacoef} leads to the Darboux invariant \( I = e^{-ct} F_2 \), also presented in Table~\ref{teotabla}. Solutions No.~4 and 5 give rise to the invariant surfaces \( F_4 = 0,\: F_4^b=0 \: F_4^c=0 \) listed in Table~\ref{teotabla}. Finally, solutions No.~6 and 7 correspond to the same invariant surface \( F_3 = 0 \), this completes the proof of Theorem \ref{teotabla}.

\section{The dynamics on the infinite sphere}\label{sinfinito}
The dynamics on the infinite sphere $\sss^2$ is given in Theorem \ref{teorema1} and proved in this section. \\

We perform the Poincar\'e compactification of the differential system \eqref{ec1}, which in the chart $U_1$ becomes
\begin{equation}\label{ecu1gral}
 \dot{u}   = (u (c + u) + v) w,\quad
\dot{v}   = a u^2 + v + uvw - b w^2,\quad
 \dot{w}   =u w^2.
\end{equation}

Considering the chart $U_1$ at  infinity, that is,  $w=0$, we observe that   for  $a\neq 0$, system \eqref{ecu1gral} possesses a parabola of equilibrium points given by $v = -a u^2$. At each point of this curve of equilibria, we have eigenvalues  $\lambda_1=1$ and $\lambda_2=0$ with multiplicity two. 
Note that if $a=0$ the curve of equilibria becomes the straight line $v=0$ with the same eigenvalues.

\begin{figure}[h!]
 \centering
\includegraphics[scale=0.45]{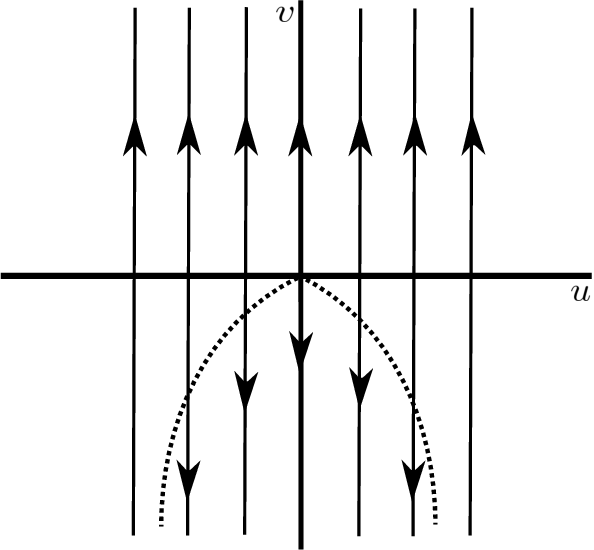}
\includegraphics[scale=0.45]{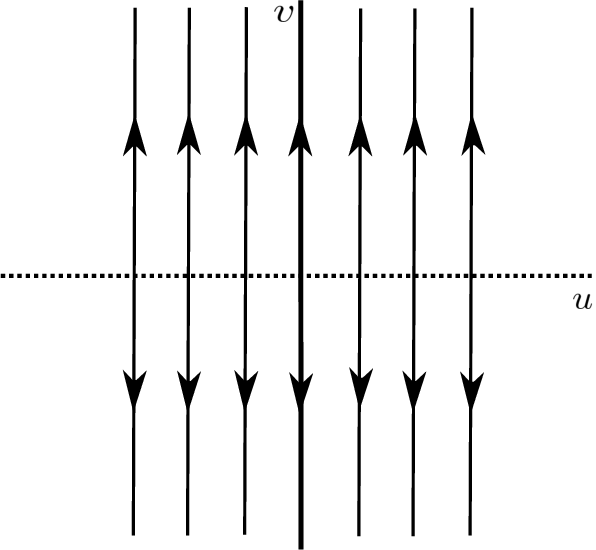}
\includegraphics[scale=0.45]{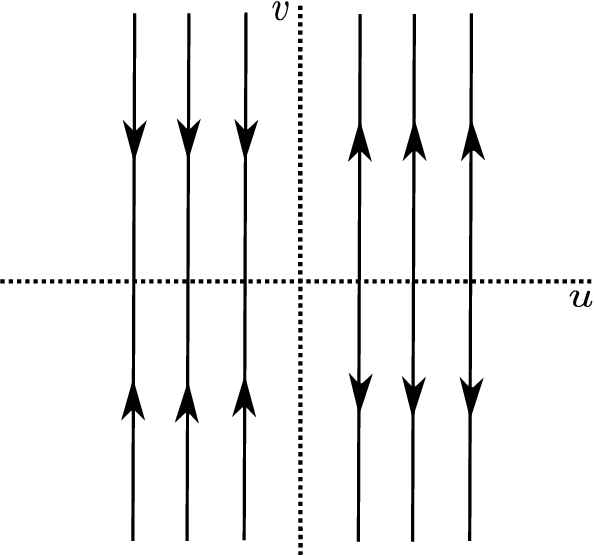}
 \caption{Local phase portraits at the origin of the local charts associated to system \eqref{ec1} at infinity. Left: local chart $U_1$ with $a>0$; Center: local chart $U_1$ with $a=0$; Right: local chart $U_2$ with $a=0$
}\label{figuw0}
\end{figure}

\begin{figure}[h!]
\centering
\includegraphics[scale=0.4]{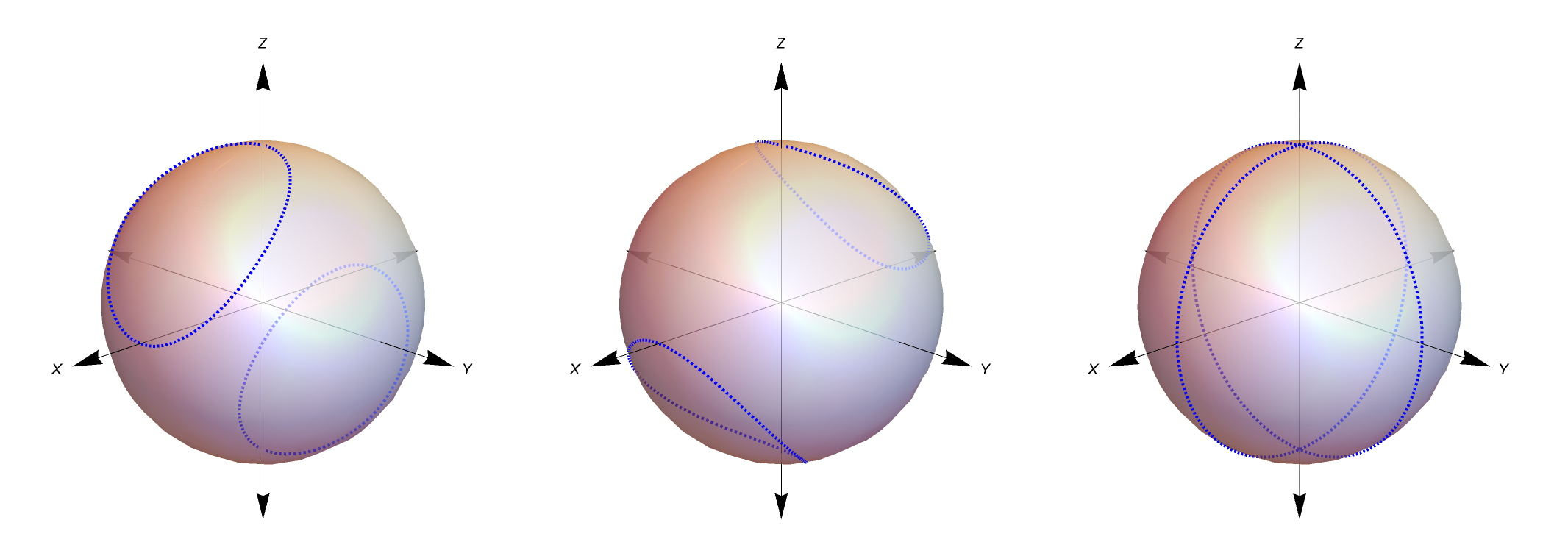}
\caption{Infinite equilibria of the differential system \eqref{ec1} on the infinite sphere. Left: $a<0$, Center: $a>0$, Right: $a=0$.}\label{infinite}
\end{figure}

The local dynamics near the origin of the differential system \eqref{ecu1gral} is given in Figure \ref{figuw0} (left and center). The parabola in the Poincar\'e sphere takes the form shown in Figure \ref{infinite}.

The differential system \eqref{ec1} in the local chart $U_2$ is
\begin{equation}\label{ecu2gral}
  \dot{u}   = -(1 + u (c + v)) w,\quad
\dot{v}  = a + uv - w(v (c + v) + b w),\quad
 \dot{w}   =-(c + v) w^2.
\end{equation}
The new equilibrium points at infinity ($w=0$) lying outside the chart $U_1$ reduce for $a=0$, to the curve of equilibria $v=0$. For $a\neq 0$,  no new equilibrium points appear. In Figure \ref{figuw0}(right) can be found the local dynamics near the origin of the differential system \eqref{ecu2gral} with $a=0$.
 
Finally, the differential system \eqref{ec1} on the local chart $U_3$ is
\begin{equation}\label{ecu3gral}
  \dot{u}  = -u (u + a v^2) -vw + b u w^2,\quad
\dot{v}   = -v(u + av^2) + w (1+cv + bvw),\quad
 \dot{w}   =-w (u + a v^2 - b w^2).
\end{equation}
and its origin on $w=0$ is linearly nonzero.
On $w=0$ rescaling the time by $u+av^2$, the differential system becomes $\dot{u}=-u, \: \dot{v}=-v,$ i.e. at the origin there is a stable node.

From the above analysis we conclude that the phase portrait on the infinite sphere is as shown in Figure~\ref{finf}, which completes the proof of Theorem \ref{teorema1}.

\section{Phase Portrait of the differential system \eqref{ec1} when $a=-1$ and $b=0$.}\label{sf1}

Here we consider $(a,b,c)=(-1,0,c)$ so the differential system \eqref{ec1} has the first integral $F_1^c$, see Theorem \ref{teotabla}. Recall that this differential system admits a one-dimensional normally hyperbolic invariant manifold $C=\{(x,0,0):x\in\mathbb{R},\,x\neq 0\}$, whose local stability depends on $c$ and on the coordinate $x_0$
(see Proposition~\ref{dynamicsNH}).

Note that $c\neq 0$ implies the existence of the invariant surface $F_2=0$ and of the Darboux invariant $I(x,y,z,t)=F_2(x,y,z)e^{-ct}$. When $c=0$, only the existence of the first integral $F_1$ is guaranteed. For this reason we must examine each case individually.

\subsection{Case $\mathbf{c\neq 0}$} 
From Table \ref{tab1} we have the invariant surfaces
    $$R_{c,h}=\{(x,y,z)\in \mathbb{R}^3:\, cx^2+2xy-2z=h\},\quad S_c=\{(x,y,z)\in \mathbb{R}^3:\, -c^2y+cxy-cz=0\}.$$
For a fixed value of $h$ the differential system \eqref{ec1} restricted to the set  $R_{h,c}$ reduces to the planar differential system 
    \begin{equation}\label{ec2}
        \dot{x}=-y,\quad \dot{y}=-\frac{h}{2} + x y +c \left(\frac{x^2}{2}+y\right),
    \end{equation}
while $S_c$ reduces to $S_{c,h}=\left\{(x,y)\in \mathbb{R}^2:\, y=\dfrac{h}{2 c}-\dfrac{x^2}{2}\right\}$.

The differential system \eqref{ec2} can have at most two finite equilibrium points.

\begin{figure}[h!]
 \centering
 \subfigure[$c<0$, $xy$-plane ]{\includegraphics[scale=0.2]{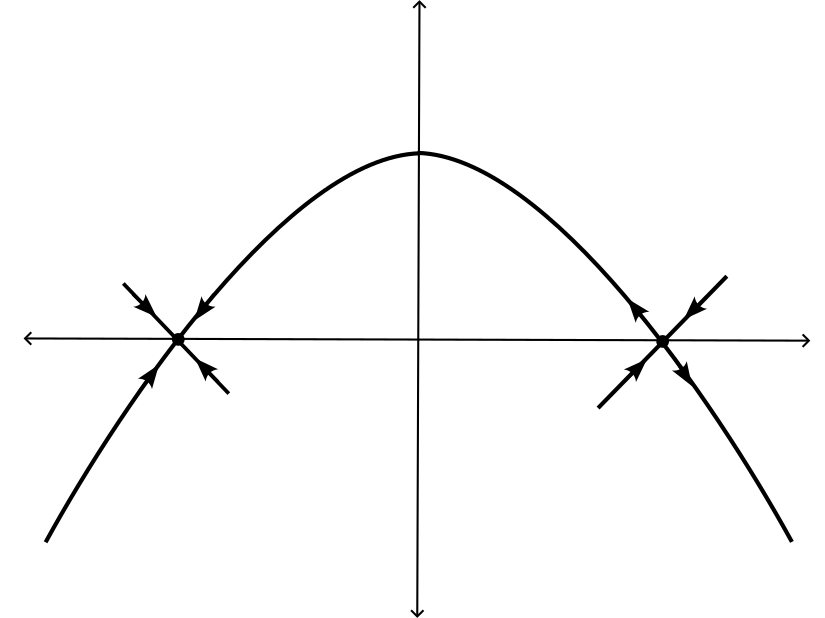}} 
\subfigure[ $c>0$, $xy$-plane]{\includegraphics[scale=0.2]{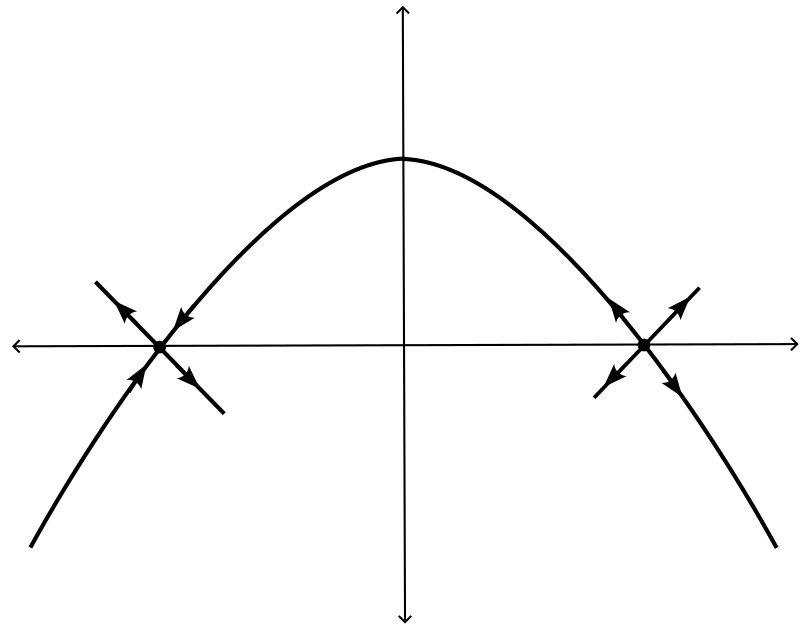}}
\caption{Dynamics of the differential system \eqref{ec2} for $hc>0$ on the invariant parabola $y=(h/c-x^2)/2$.}\label{graficoheteroclinas}
\end{figure}

If $hc>0$ then system \eqref{ec1} has two equilibria, $E_{\pm}=\left(\pm \sqrt{h/c},0\right)$, with eigenvalues $\lambda_1^{\pm}=c$ and $\lambda_2^{\pm}=\pm \sqrt{h/c}$. Hence, it follows that if $c, h<0$, then $E_{-}$ is a stable node and $E_{+}$ is a saddle, while if $c,h>0$, then $E_{-}$ is a saddle and $E_{+}$ is an unstable node. Note also that $E_{\pm}\in S_{c,h}$, which implies that $E_{-}$ and $E_{+}$ are connected by a heteroclinic orbit given by the parabola defined by $S_{c,h}$. Taking this into account, we obtain the invariant manifold $W^u(E_{+})=\{(x,y): \, x>-\sqrt{h/c}\}\cap S_{c,h},$   for  $c,h<0$; and  $W^s(E_{-})=\{(x,y): \, x<\sqrt{h/c}\}\cap S_{c,h}, \mbox{ for } c,h>0$. Using the above information we can give the local dynamics between $E_{-}$ and $E_{+}$  (see Figure \ref{graficoheteroclinas}) 

In order to give the phase portrait of system \eqref{ec2} on the Poincar\'e disc we study the dynamics at infinity through the Poincar\'e compactification of $\mathbb{R}^2$.

In the local chart $U_1$ (see Subsection \ref{sr2}) the differential system \eqref{ec2} takes the form
\begin{equation}\label{ec2U1}
    \dot{u}=u+c \: u\: v+\dfrac{c}{2}-\dfrac{h\: v^2}{2}+u^2\: v, \quad \dot{v}= u\: v^2,
\end{equation}
which, at infinity, i.e. when $v=0$, has the semi-hyperbolic equilibrium point $E_1=(-c/2,0)$ with eigenvalues $\lambda_1=0$ and $\lambda_2=1$. Translating  $E_1$ to the origin of coordinates and diagonalizing the linear terms, we obtain the system
\begin{equation}\label{ec2U1J}
\begin{array}{rll}
    \dot{u}&=A(u,v)&=4 c^2 u^3+2 c u^2-4 u^2 v\\[1pc]
\dot{v}&=v+B(u,v)&=v+2 c^3 u^2+4 c^2 u^2 v-8 h u^2-4 u v^2.
\end{array}\end{equation}

\begin{figure}[h!]
 \centering
 \subfigure[$c<0$, $uv$-plane ]{\includegraphics[scale=0.7]{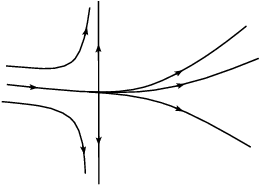}} \qquad
\subfigure[ $c>0$, $uv$-plane]{\includegraphics[scale=0.7]{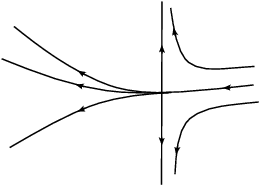}}\\
 \subfigure[$c<0$, $xy$-plane ]{\includegraphics[scale=0.7]{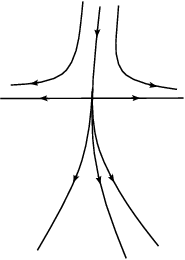}}  \qquad
\subfigure[ $c>0$, $xy$ plane]{\includegraphics[scale=0.7]{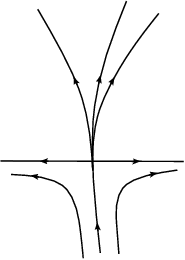}}
\caption{Local phase portraits at the equilibrium $E_1$ of the differential system \eqref{ec2U1} for $c\: h>0$. (a), (b): System \eqref{ec2U1J}. (c),(d): System \eqref{ec2U1}.}
\label{graficof2b}
\end{figure}

Following the notations and results of Theorem 2.19 in \cite{llibre1} we arrive at $f(u)=a_2u^2+a_3u^3+a_4u^4+\cdots=-2 (c^3 - 4 h) u^2 +\mathcal{O}(u^4)$, and $g(u):=A(u,f(u))= -8cu^2+\mathcal{O}(u^3)$. Thus,  we have from statement \textit{(iii)} of that Theorem, that when $m$ is even and $a_m=-8c\neq  0$, the origin of the differential system \eqref{ec2U1J} is a saddle-node, as shown in Figure \ref{graficof2b}(a-b). In Figure \ref{graficof2b}(c-d) it is shown the local phase portrait of the equilibrium $E_1$ of the differential system \eqref{ec2U1}.

On the local chart $U_2$ the differential system associated to \eqref{ec2} takes the form
    \begin{equation}\label{ec21U2}
    \dot{u}=-v  -c \: u \: v -u^2 -\frac{c\:  u^3}{2}+\frac{h}{2}\:   u \: v^2,\quad \dot{v}=-u\: v  -c \: v^2 -\frac{c}{2}\:   u^2\:  v+\frac{h }{2}\: v^3,
\end{equation}
where it is clear that the origin is an equilibrium point. This equilibrium has zero eigenvalues, with a linear matrix not identically zero, i.e. the origin of $U_2$ is nilpotent.

\begin{figure}[H]
    \centering
  \subfigure[]{\includegraphics[width=0.25\linewidth]{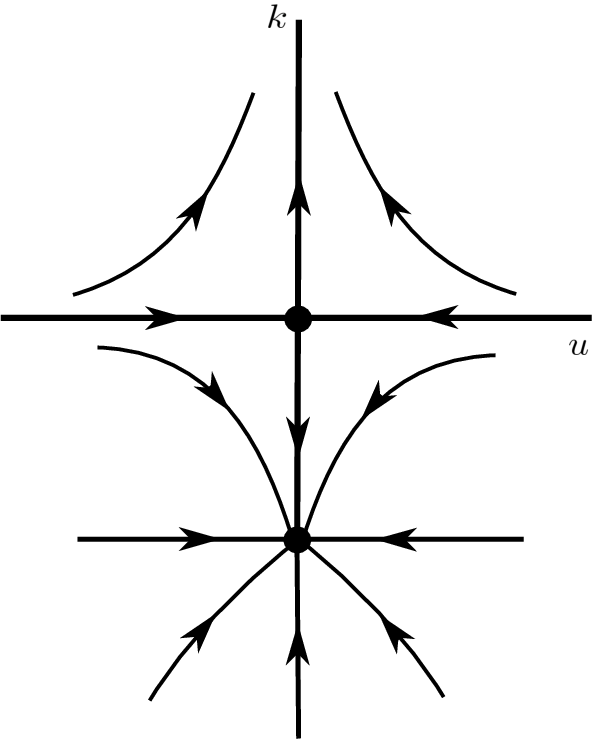}} \quad
     \subfigure[]{\includegraphics[width=0.25\linewidth]{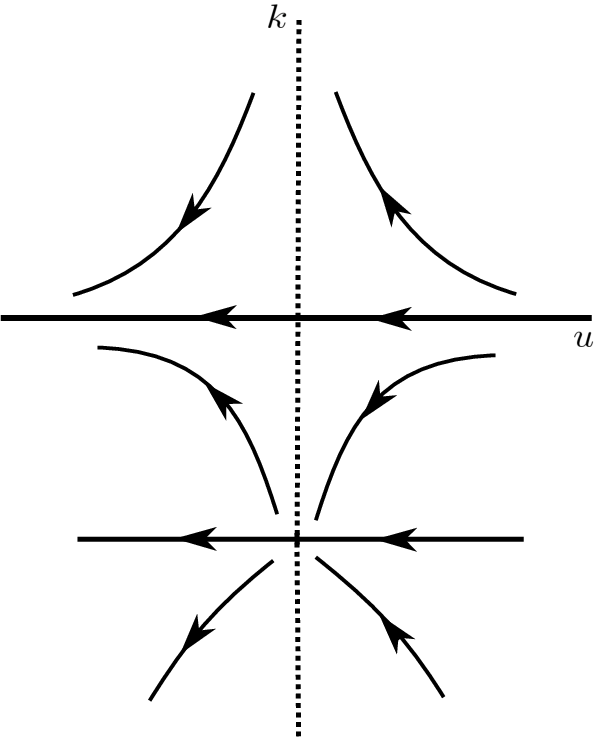}} \\
   \subfigure[]{\includegraphics[width=0.25\linewidth]{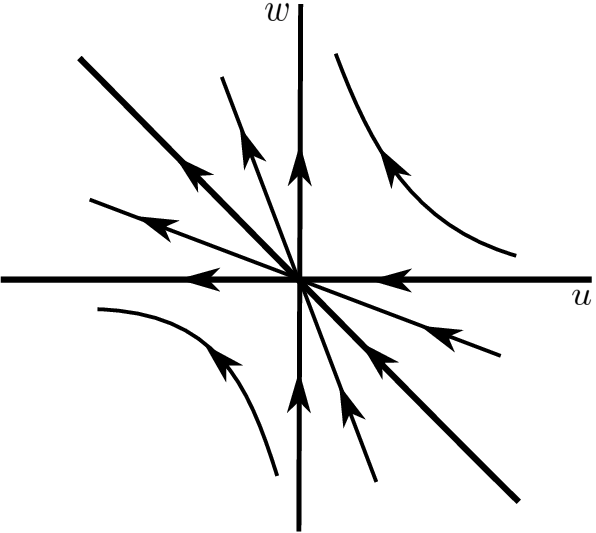}} \quad
    \subfigure[]{\includegraphics[width=0.25\linewidth]{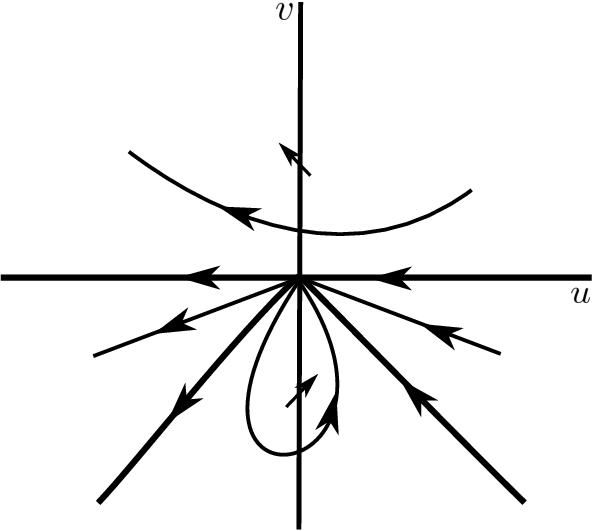}} 
    \caption{Blow-ups at the origin of the differential system \eqref{ec21U2}. (a): System \eqref{u2bu2d}, (b): System \eqref{u2bu2}, (c): System \eqref{u2bu1}, (d): System \eqref{ec21U2}.}
    \label{fu2bu}
\end{figure}

We perform a blow-up of the origin of the differential system \eqref{ec21U2}. We consider the change of coordinates $(u,v)\to (u,v/u)=(u,\omega)$ and obtain the differential system
\begin{equation}\label{u2bu1}
    \dot{u}=\frac{1}{2} u\left(-2 \omega-2 u-2\:  c\: u \: \omega -c\:  u^2+h \; u^2\omega^2 \right), \quad \dot{\omega}=\omega^2.
\end{equation}
The differential system \eqref{u2bu1} has a unique equilibrium point: the origin, and it is degenerate. We proceed to do a second blow-up considering $k=\omega\: u$ and get the differential system
\begin{equation}\label{u2bu2}
\begin{array}{rl}
    \dot{u}&=\frac{1}{2} u^2 \left(-2 c k u-c u+h k^2 u^3-2 k-2\right), \\
    \dot{k}&=-\frac{1}{2} k u \left(-2 c k u-c u+h k^2 u^3-4 k-2\right),
    \end{array}
\end{equation}
eliminating the common factor $u$, the differential system \eqref{u2bu2} becomes
\begin{equation}\label{u2bu2d}
\begin{array}{rl}
    \dot{u}&=\frac{1}{2} u \left(-2 c k u-c u+h k^2 u^3-2 k-2\right), \\
    \dot{k}&=-\frac{1}{2} k \left(-2 c k u-c u+h k^2 u^3-4 k-2\right).
    \end{array}
\end{equation}
The differential system \eqref{u2bu2d} has two hyperbolic equilibria: the origin with eigenvalues $1,-1$ that is a saddle with its local stable separatrix on the $u$-axis and its local unstable separatrix on the $k$-axis. The second equilibria is $(0,-1/2)$ that is a stable node with eigenvalues $-1/2$ and $-1$.
Going back through the blow-ups, and considering the vector field on $u=0$, we get that the local phase portrait at the origin of the differential system \eqref{ec21U2} is as in Figure \ref{fu2bu}(d). Thus, the hyperbolic sector is on the region $v$ positive, then on the Poincar\'e disc it is in the north pole, and the elliptic sector and two parabolic sectors correspond to the dynamics on the local chart $V_2$, this is, on the south pole of the Poincar\'e disc.
 In Figure \ref{fu2bu} it is shown the blow-ups applied and its reconstruction.

\begin{figure}[h!]
 \centering
\centering
 \subfigure[$c,h<0$]{\includegraphics[scale=0.15]{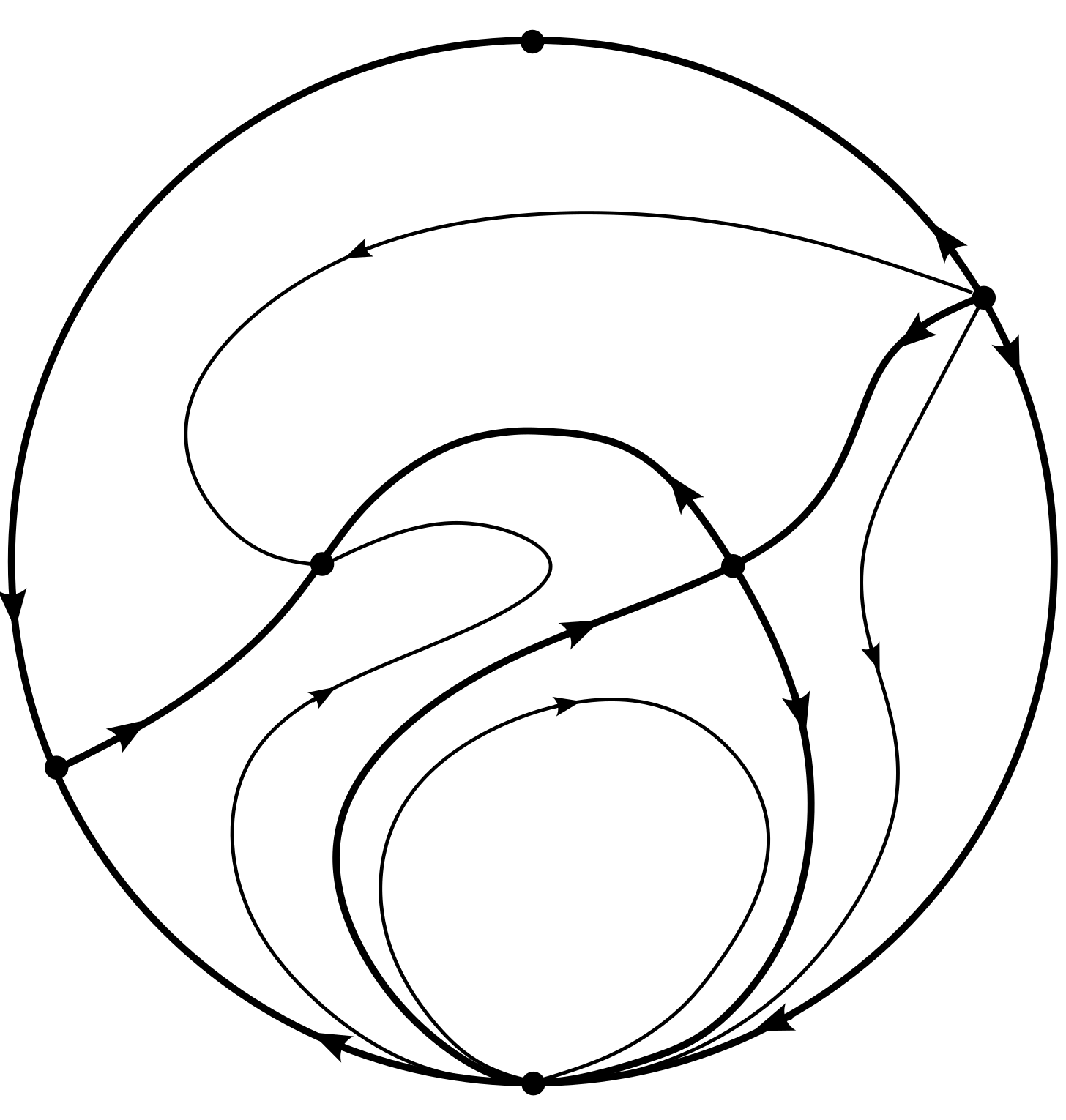}} \qquad
  \subfigure[$c,h>0$]{\includegraphics[scale=0.15]{global1.png}} 
\caption{Phase portraits of the differential system \eqref{ec2} in the Poincar\'e disc $\mathbb{D}$ for $c \ h >0 $. }\label{graficof4}
\end{figure}

The previous analysis of the finite and infinite equilibria implies that the global dynamics of the differential system \eqref{ec2} can be visualized on the Poincar\'e disc shown in Figure \ref{graficof4}.

If $c\:h< 0$ the differential system \eqref{ec2} has no finite equilibria. However, the behavior at infinity is the same as in the case $c\:h>0$.Therefore, the global dynamics on the Poincar\'e disc is topologically equivalent 
to the phase portrait shown in Figure~\ref{fglobalconintegral1}(b).

If $h=0,\:\: c\neq 0$, we obtain that the origin is the only finite equilibrium of the differential system \eqref{ec2}, which  corresponds to a semi-hyperbolic one with eigenvalues $0$ and $c$. After diagonalizing the linear part, we get the differential system 
$$
    \dot{x}=A(x,y) =\dfrac{x^2}{2}-\dfrac{y^2}{2c^2}, \qquad
   \dot{y}=c\ y + B(x,y) =c \ y + c\  A(x,y). 
$$

\begin{figure}[h!]
\centering
\centering
\subfigure[$h=0, c>0$]{\includegraphics[scale=0.25]{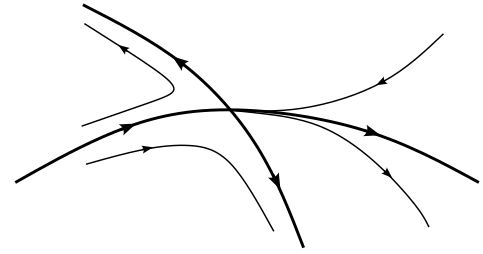}} 
\subfigure[ $h=0, c<0$]{\includegraphics[scale=0.25]{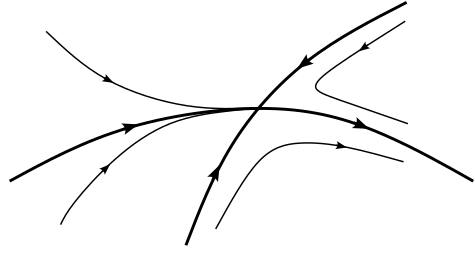}}
\caption{Local phase portraits at the origin  of the differential system \eqref{ec2} for $h=0 $. }\label{graficof5}
\end{figure}

Following Theorem 2.19 of \cite{llibre1} we obtain $f(x)=-\frac{x^2}{2}+\mathcal{O}(x^3)$ and let $g(x):=A(x,f(x))=x^2/2+\mathcal{O}(x^3)$.  According to statement \textit{(iii)} of that theorem, for the case when $m$ is even and $a_m=1/2\neq 0$ we have that the origin of the differential system  \eqref{ec2} is a saddle-node, as it is shown in Figure \ref{graficof5}.

The study of the infinite equilibria remains as before. Thus, the phase portrait of the differential system \eqref{ec2} when $h=0, c\neq 0$ is topologically equivalent to the one shown in Figure \ref{fglobalconintegral1}(c).

\subsection{Case $\mathbf{c= 0}$}. We divide the study into two cases.\\

If $c=0,\:\: h \neq 0$, then the differential system \eqref{ec2} does not have finite equilibrium points.
The study at infinity gives only the equilibrium points located at the origin of the local chart $U_1$ and at the origin of the local chart $U_2$. Furthermore, the  associated differential system on $U_1$ is
$$    \dot{u}  = u + u^2\ v - h\ v^2/2, \quad
   \dot{v}= u\ v^2$$
and on $U_2$ is
$$
    \dot{u}  = -u^2 - v + h \ u\ v^2/2, \quad
   \dot{v}=v (-2 u + h\ v^2)/2. $$

The local phase portrait at the origin of $U_2$ is described in the first case $c\ h>0$. 
We now look for the local phase portrait at the origin of $U_1$. As before it is a semi-hyperbolic equilibrium point and following Theorem 2.19 of \cite{llibre1} we get $f(u)=h\ u^2/2+O(u^5)$ and $g(u)=h\ u^4/2$, then it is a saddle-node.

Note that its dynamics coincides with that of the case $ch<0$. 
Hence, the global dynamics on the Poincar\'e disc is topologically equivalent 
to the phase portrait shown in Figure~\ref{fglobalconintegral1}(b).

Finally, if $c=h=0$ the differential system \eqref{ec2} reduces to \begin{equation}\label{ecch0}\dot{x}=-y, \qquad \dot{y}=xy,\end{equation}
which has the curve $y=0$ filled with equilibria. Introducing the time reparametrization  $dt/d\tau=1/y$, then in the new time the differential system \eqref{ecch0} becomes $x'=-1, \quad y'=x.$
The differential system associated at the infinite in the local chart $U_1$ and $U_2$ are 
$$\dot{u}=1+uv, \quad \dot{v}=v^2, \quad \mbox{ and } \quad
\dot{u}=-u^2-v, \quad \dot{v}=-uv,$$
respectively.
Hence the unique equilibrium at  infinity is located at the origin of $U_2$. By arguments  analogous to those of the first case,  the corresponding local phase portrait consists of one elliptic sector in  $V_2$ and one hyperbolic sector in $U_2$. Figure \ref{fglobalconintegral1}(d) shows the global phase portrait of the differential system \eqref{ec2} when $c=h=0$.

This conclude the proof of Theorem \ref{teoppconintegral}

\section{Dynamics of the differential system  \eqref{ec1} in the presence of the Darboux Invariant.}\label{sf2}

According to Table \ref{tab1} the existence of a Darboux invariant is guaranteed when $a=-1$ and $bc\neq 0$, obtaining the invariant surface $S=\{ (x,y,z): F_2(x,y,z)=0\}$.
We note that the differential system \eqref{ec1} restricted to the set $S$ (or equivalently $z=(b - c^2 y + c x y)/c$) takes the form
\begin{equation}\label{sistf2}
    \dot{x}=-y, \,\, \dot{y}=\frac{b}{c}+xy.
\end{equation} 
Rescaling $y\mapsto \alpha y$ and $dt=\beta d\tau$, with $\alpha=\frac{b}{c}=\frac{1}{\beta}$, we obtain the parameter-free system $x'=-y, \,\, y'=1+xy$ that does not have finite equilibrium points. 

We look for infinite equilibria through the Poincar\'e compactification. In the chart $U_1$ the above differential system is expressed as $u'=u+v^2+u^2 v,\, v'=u v^2$, where the only equilibrium is $(0,0)$ with eigenvalues $1$ and $0$. In order to apply Theorem 2.19 of \cite{llibre1}, we get the functions $v=f(u)=-u^2+\mathcal{O}(u^3)$  and $g(u)=-u^4 + \mathcal{O}(u^5)$. Therefore, the local phase portrait at the origin is saddle-node.

In the chart $U_2$ we get the system 
\begin{equation}\label{u2f2}
    u'=-v-u^2-u v^2,\,\, v'=-u v-v^3.
\end{equation}

Note that the differential system \eqref{u2f2} can be considered as the differential system \eqref{ec21U2} with $c=0$ and $h=-2$. Thus the analysis of its local phase portrait follows from the analysis of the differential system \eqref{ec21U2} and it is shown in Figure \ref{fu2bu}(a). 

\begin{figure}[h!]
 \centering
 \subfigure[$bc>0$]{\includegraphics[scale=0.25]{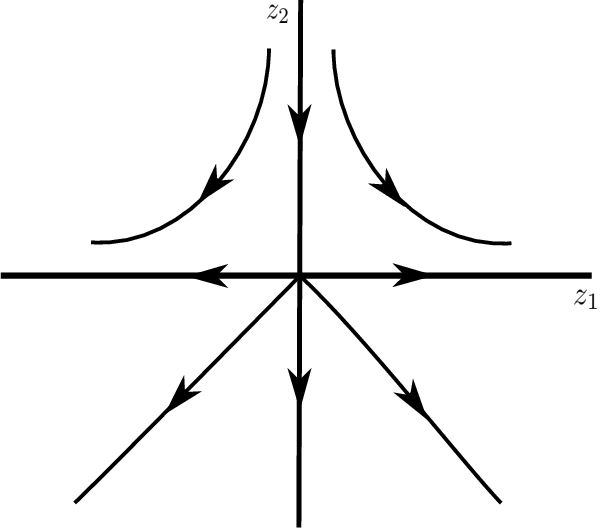}}  
  \subfigure[$bc<0$]{\includegraphics[scale=0.25]{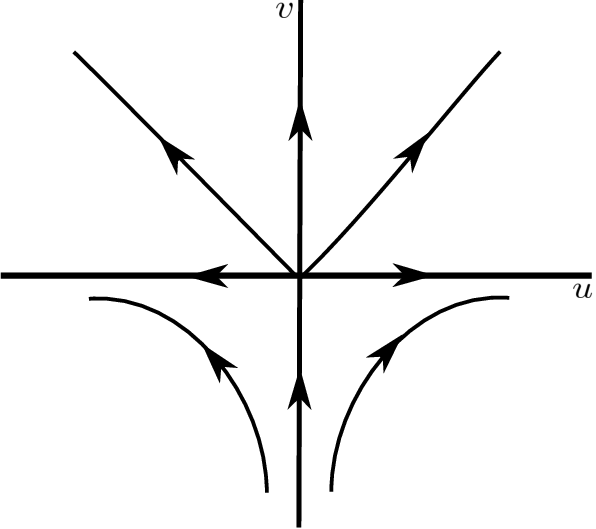}}  
  \subfigure[$bc>0$]{\includegraphics[scale=0.25]{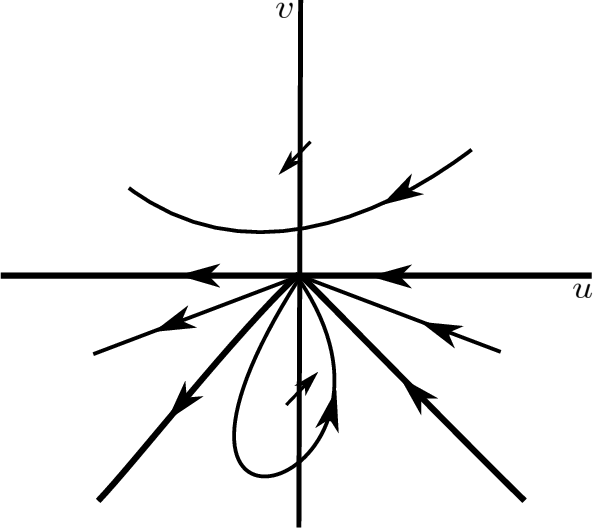}}  
  \subfigure[$bc<0$]{\includegraphics[scale=0.25]{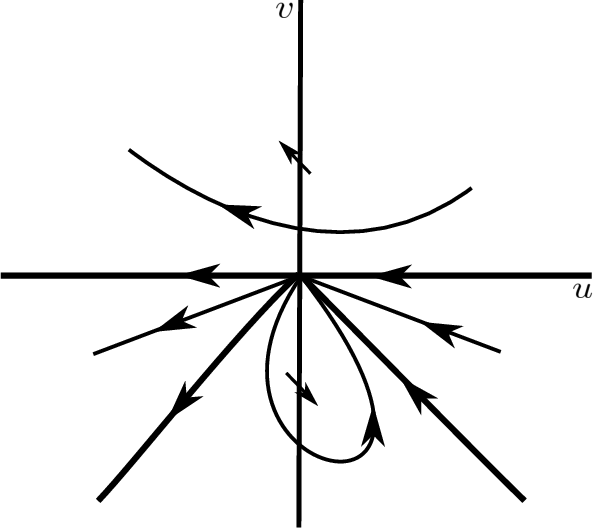}}  
\caption{Local phase portrait at the origin of the local charts $U_1$ and $U_2$ associated to the differential system \eqref{sistf2}. Figures (a) and (b) in chart  $U_1$. and Figures (c) and (d) in chart $U_2$.}\label{figu6}
\end{figure}

Considering the sign of $bc$ we give the local phase portrait at the origin of local charts $U_1$ and $U_2$ associated to system \eqref{sistf2} in Figure \ref{figu6}.

We give the global phase portrait of system \eqref{sistf2} on the surface $F_2=0$ in the Poincar\'e disc in Figure \ref{graficof2}.

\noindent
We now describe the dynamics the Darboux invariant surface \(F_2=0\).

Note that if \( bc>0 \), every trajectory contained in \(F_2=0\) has its
\(\alpha\)-limit at the origin of the local chart \(V_2\), which corresponds to the south pole of the Poincar\'e disc, while its \(\omega\)-limit goes to one of the equilibrium points at infinity, namely at the origins of the local charts \(U_2\), \(U_1\), or \(V_1\). If \( bc<0 \), the situation is reversed: every trajectory on \(F_2=0\) has its \(\omega\)-limit at the south pole of the Poincar\'e disc, whereas its \(\alpha\)-limit must goat the origin of \(U_2\), \(U_1\), or \(V_1\).

\medskip

Following Lemma ~\ref{lemaFinf} the extension of the invariant surface \(F_2=0\) to the boundary of the Poincar\'e ball is contained in the set
\[
\bar{S}
=\{(y_1,y_2,y_3,y_4)\in\mathbb{S}^3:\,
y_4=0,\; y_1^2+y_2^2+y_3^2=1,\; y_1y_2=0\},
\]
that is, the invariant surface at infinity is characterized by the condition \(y_1y_2=0\) on the infinite sphere \(\mathbb{S}^2\).

Since $X\cdot\nabla F_2 = c F_2$, the cofactor associated to $F_2$ is constant. Thus, the function $I=F_2(x,y,z)e^{-ct}$ is a Darboux invariant of the differential system~\eqref{ec1}, then, along any trajectory $\varphi_p(t)$ one has
\[
F_2(x(t),y(t),z(t)) = F_2(x(0),y(0),z(0))\,e^{-ct},
\]
so that $F_2$ varies exponentially along the flow.
Consequently, if $c>0$ then $F_2(x(t),y(t),z(t))\to 0$ as $t\to+\infty$ and $|F_2(x(t),y(t),z(t))|\to\infty$ as $t\to-\infty$, while for $c<0$ the situation is reversed.

Therefore, by Proposition~\ref{Propalphaomega}, if $c>0$ the $\omega$-limit set of any trajectory is contained in $\{F_2=0\}\cap\mathbb{S}^2$ inside the Poincar\'e ball $\mathbb{B}$, whereas its $\alpha$-limit set is contained in $\overline{\{F_2=0\}}$. If $c<0$, the roles of the $\alpha$- and $\omega$-limit sets are interchanged.

Moreover, consistently with the characterization of $\bar S$, the extension of the invariant surface $F_2=0$ to infinity contains equilibrium points located at the origins of the local charts $U_i$ and $V_i$, for $i=1,2,3$.
For instance, in the local coordinates of the chart $U_1$, the condition $F_2=0$ at infinity reduces to $y_1y_2=0$, which is equivalent to $u=0$ and hence includes the origin of this chart. Analogous statements hold for the remaining local charts.

We now analyze the dynamics along the invariant surface \(\overline{S}\) in the local coordinates of each chart. In the charts \(U_1\) and \(U_2\), the set \(\overline{S}\) is represented by \(u=w=0\).\\

In the chart \(U_1\) the differential system restricted to \(\overline{S}\) admits the general solution \((0,v_0 e^{t},0)\), while in the chart \(U_2\) the differential  system restricted to \(\overline{S}\) admits the general solution \((0,-t+v_0,0)\). 
The corresponding trajectories on the Poincar\'e sphere are given by
\[
\gamma_1(t)= \frac{(1,0,v_0 e^{t})}{\sqrt{1+v_0^2 e^{2t}}} \mbox{ and }
\gamma_2(t)= \frac{(0,1,-t+v_0)}{\sqrt{1+(v_0-t)^2}},
\]
respectively.

A direct computation shows that $\gamma_1(t)$ connects the point $(1,0,0)$ on the equator with the pole $(0,0,\operatorname{sgn}(v_0))$, while $\gamma_2(t)$ connects the north pole $(0,0,1)$ with the south pole $(0,0,-1)$.

The dynamics at infinity is illustrated in Figure~\ref{finf} (left).\\
From the previous analysis we have proved the statements of Theorem~\ref{teoppconf2}.

\section{System \eqref{ec1} on the invariant algebraic surfaces.}\label{sf3f4}

From Table \ref{tab1} the differential system \eqref{ec1} can have four invariant algebraic surfaces. We study each one separately.

\subsection{Dynamics of the differential system \eqref{ec1} when $a=b=0$.}\label{ssf3}

The set of points satisfying \( F_3=z^2 = 0 \) defines the invariant plane $z=0$ when \( a = b = 0 \). Under these conditions the differential system  \eqref{ec1} takes the form
\begin{equation}\label{ecf3}
    \dot{x}=-y , \qquad
    \dot{y}=cy +z, \qquad
    \dot{z}= xz.
\end{equation}
Upon restricting the differential system~\eqref{ecf3} to the invariant  plane $z=0$, it reduces to $$\dot{x} = -y, \qquad \dot{y} = cy,$$
reparametrizing in the time by $dt/d\tau =1/y$ we get the differential system 
\begin{equation}\label{sisf3d}
x'=-1, y'=c,\end{equation}
which dynamics is decreasing in the $x$-direction, and if $c>0$ $(c<0)$ is increasing (decreasing) in the $y$-direction.
On $U_1$ the differential system \eqref{sisf3d} becomes $z'_1=c+u, \quad z'_2=2$. Thus we have one equilibria at $(-c,0)$ with eigenvalues $1$ of multiciplity two, thus is an unstable node. On the local chart $U_2$ the origin is not an equilibrium point. 

The dynamics of the differential system \eqref{ecf3} on the plane $z=0$ is shown in Figure~\ref{F30=0}.

\subsection{Dynamics of the differential system  \eqref{ec1} when $a=1/2$ and $bc=0$.}

The invariant surfaces $F_4^b=0$ and $F_4^c=0$ listed in Table~\ref{tab1} exist only in the case $a=1/2$, and correspond respectively to the parameter choices $b=0$ and $c=0$.

At infinity, the extension of the invariant surface is determined by the homogeneous part of $F_4$. Indeed, following Lemma~\ref{lemaFinf} the algebraic invariant surface of degree two extends to the boundary of the Poincar\'e ball as
\[
\bar F_4 = y_2^2 + 2y_1y_3 = 0, \qquad (y_1,y_2,y_3)\in\mathbb S^2.
\]
In the local chart $U_1$ this condition reads
\[
\bar F_4 \!\left(\frac{1}{w},\frac{u}{w},\frac{v}{w}\right)
= \frac{u^2}{w^2} + \frac{2v}{w^2} = 0,
\mbox{ 
or, equivalently, 
}
v = -\frac{u^2}{2},
\]
which corresponds to a parabola of equilibrium points at infinity. This curve coincides with the set of equilibria obtained in the analysis of the local chart $U_1$ in Section~3.

In the compactified space this curve corresponds to the invariant parabola of equilibria at infinity, shown in Figure~\ref{infinite}, which is
\[
\mathcal{P}=\{(y_1,y_2,y_3)\in \mathbb{S}^2 \;:\; y_2^2+2y_1y_3=0\}.
\]

\textbf{Case $b=0$:}
If $b=0$, the differential system takes the form
\begin{equation}\label{ecf4}
 \dot{x}=-y, \qquad
 \dot{y}=cy+z, \qquad
 \dot{z}= \frac{y^2}{2}+xz.
\end{equation}
The differential system~\eqref{ecf4} has a curve of finite equilibria given by $(x_0,0,0)$. The sign of $c$ determines the eigenvalue $c$ of the Jacobian matrix at $(x_0,0,0)$, while the remaining eigenvalues are $0$ and $x_0$.

The restriction of the system to the invariant surface $S=\{F_4^c=0\}$ 
\[
\dot{y}=cy+z, \qquad \dot{z}=2cz.
\]
The flow ofthe differential system restricted to $S$ is 
\[
\varphi(t,(x_0,y_0,z_0))=
\left(
2c-\frac{\left(z_0(e^{ct}-1)+cy_0\right)^2}{2c^2z_0},
\;
y_0e^{ct}+\frac{z_0e^{ct}(e^{ct}-1)}{c},
\;
z_0e^{2ct}
\right),
\quad z_0\neq 0,
\]
whereas $\varphi(t,(x_0,0,0))=(x_0,0,0)$ corresponds to equilibrium points on the $x$-axis. If $z_0=0$, then $z(t)\equiv 0$ and the dynamics on $S$ reduces to the one-dimensional equation $\dot y = cy$, which yields either an equilibrium solution when $y_0=0$, or a trivial exponential behavior when $y_0\neq 0$. Hence in what follows we restrict our analysis to initial conditions on $S$ satisfying $z_0\neq 0$.

\begin{figure}[h!]
\centering
\subfigure[$b=0,\; c^2>0$]{\includegraphics[width=3.5cm]{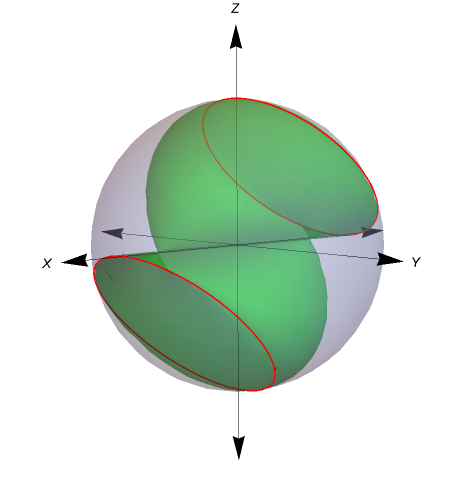}}\hspace{0.3cm}
\subfigure[$b>0,\; c=0$]{\includegraphics[width=3.5cm]{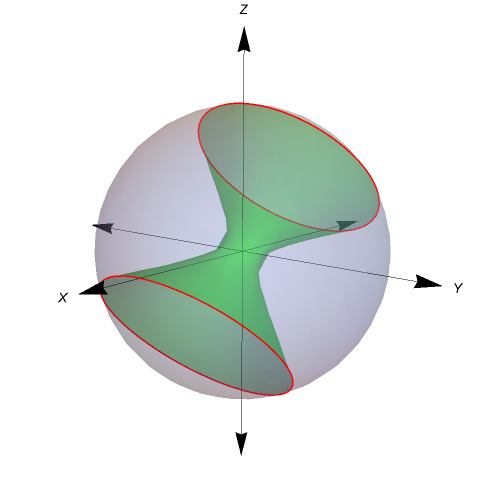}}\hspace{0.3cm}
\subfigure[$b<0,\; c=0$]{\includegraphics[width=3.5cm]{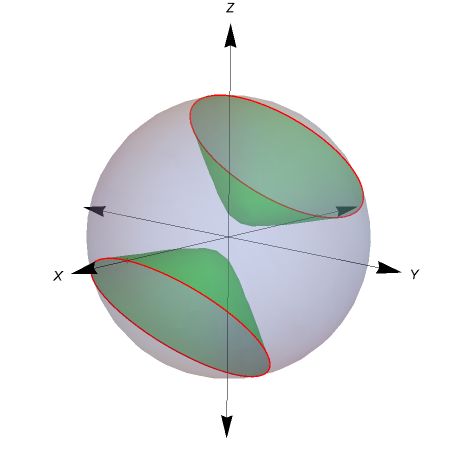}}
\caption{Invariant algebraic surfaces inside the Poincar\'e ball for the case
$a=1/2$ and $bc=0$. Subfigures (a)correspond to the surface
$F_4^c=0$ ($b=0$), while (b)–(c) correspond to the surface
$F_4^b=0$ ($c=0$).}
\label{fig:inv-surfaces-bc0}
\end{figure}

Let
\begin{equation}\label{comp-flow}
\Phi(t)=(y_1(t),y_2(t),y_3(t))=
\frac{\varphi(t,(x_0,y_0,z_0))}
{\sqrt{1+\|\varphi(t,(x_0,y_0,z_0))\|^2}}
\end{equation}
be the compactified solution of the differential system restricted to $S$ (see Figure~\ref{fig:inv-surfaces-bc0}(a). The invariant surface $S$ is explicitly given by
\[
S=\{(y_1,y_2,y_3)\in \mathbb{R}^3:\ \bar{F}_4^c(y_1,y_2,y_3)=0
\ \wedge\ y_1^2+y_2^2+y_3^2\leq 1\},
\]
where $\bar{F}_4^c$ denotes the compactified expression of $F_4^c$,
\[
\bar{F}_4^c(y_1,y_2,y_3)=
\left(y_2^2+2y_1y_3\right)^2+16c^2y_3^2\left(y_1^2+y_2^2+y_3^2-1\right).
\]

The explicit form of the flow on $S$ allows to determine its asymptotic behavior as $t\to\pm\infty$. Indeed, using the expression of
$\varphi(t,(x_0,y_0,z_0))$ with $z_0\neq 0$, it follows that
\[
\lim_{t\to +\infty}\Phi(t)=
\begin{cases}
\in \mathcal{P}, & c>0,\\
\in \{(\pm1,0,0)\}\subset\mathbb{S}^2, & c<0,
\end{cases}
\qquad
\lim_{t\to -\infty}\Phi(t)=
\begin{cases}
\in \mathcal{P}, & c<0,\\
\in \{(\pm1,0,0)\}\subset\mathbb{S}^2, & c>0.
\end{cases}
\]

The orbits on $S$ are shown in Figure \ref{curv_int}(a).

\begin{figure}[h!]
\centering
\includegraphics[scale=0.25]{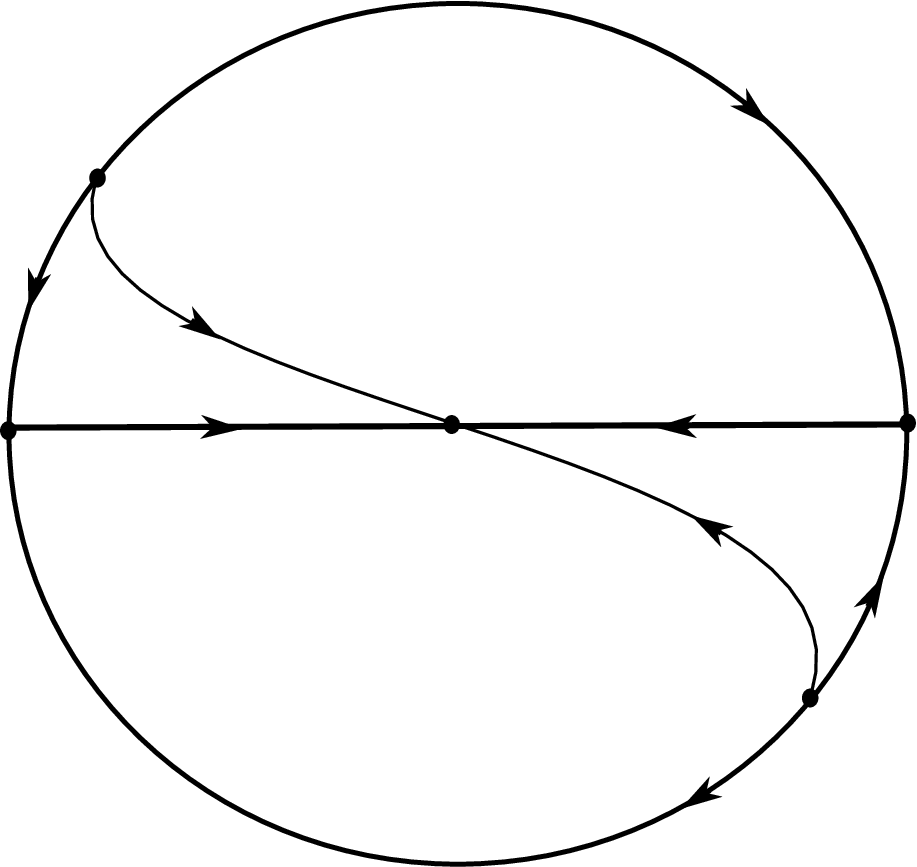} \qquad
\includegraphics[scale=0.25]{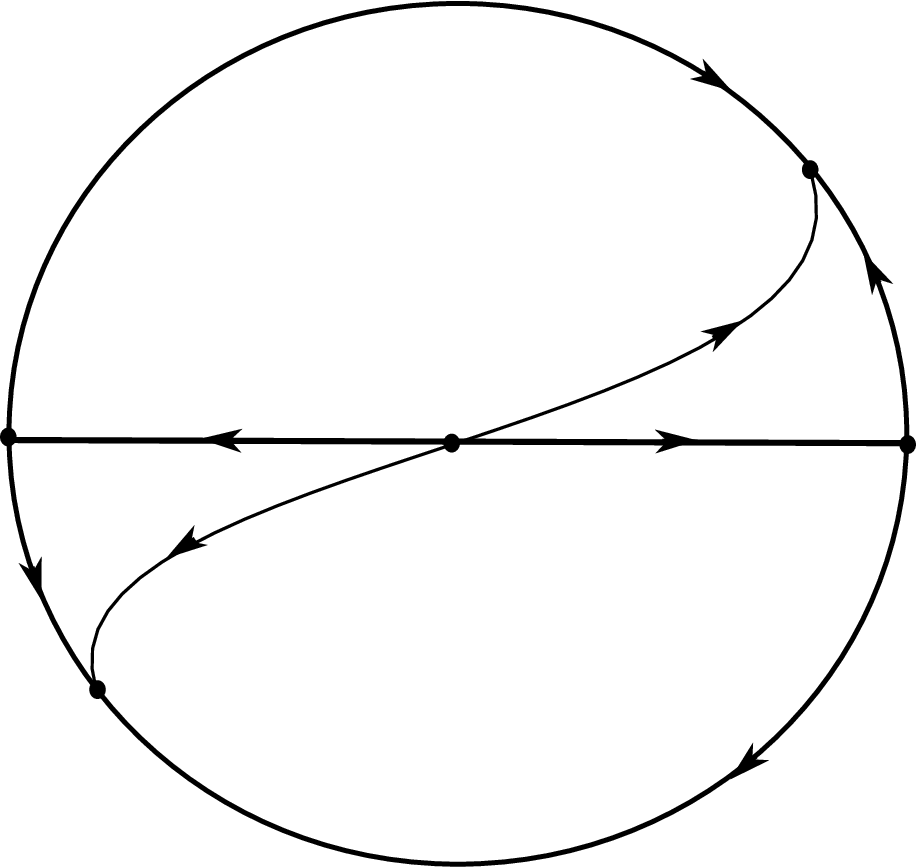} 
\includegraphics[width=0.25\linewidth]{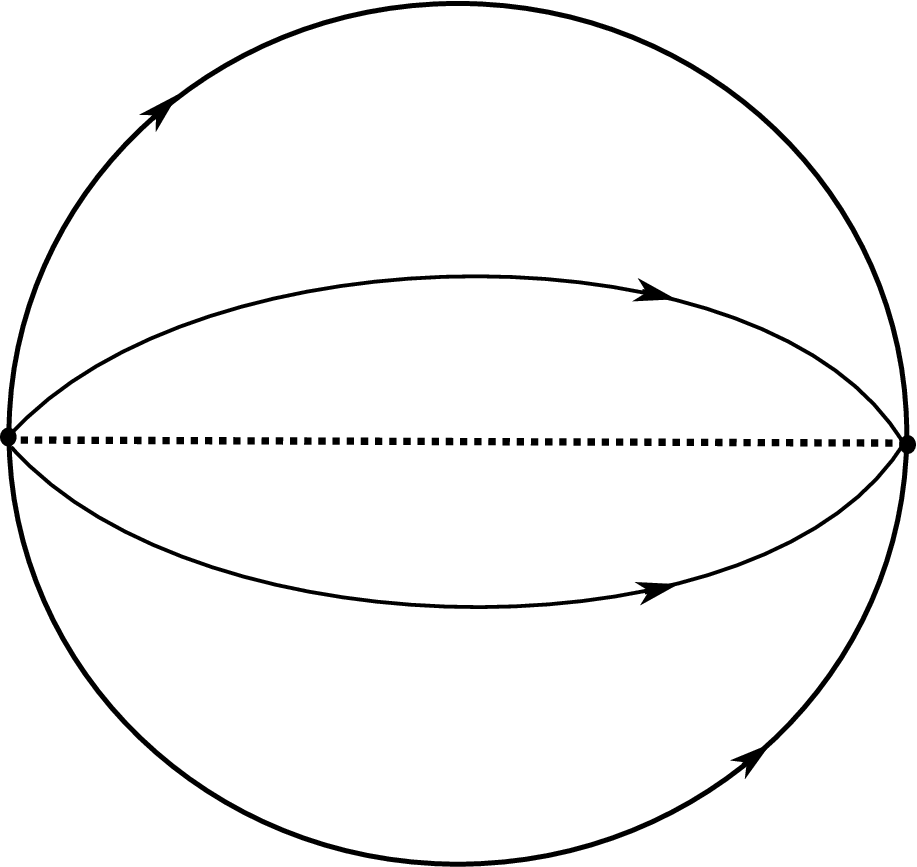}
\caption{Global phase portrait of the differential system \eqref{ecf4} on the invariant surface
$F_4^c=0$ projected onto the $yz$-plane.
Left: $c<0$, Center: $c>0$, Right: $c=0$.}\label{ff40cp}
\end{figure}

For completeness we briefly relate the previous results with the classical planar description of the dynamics on the invariant surface $F_4^c=0$. As shown above the restriction of the differential system~\eqref{ecf4} to $F_4^c=0$ leads to a two-dimensional dynamics whose qualitative behavior depends on the parameter $c$.
When $c\neq 0$, the origin is the unique equilibrium point and it is a node, stable for $c<0$ and unstable for $c>0$. When $c=0$, the differential system admits a curve of equilibrium points given by $z=0$.
The corresponding global phase portraits on the $yz$-plane are shown in
Figure~\ref{ff40cp}, and they are fully consistent with the asymptotic behavior on the Poincar\'e ball described above.

\textbf{Case $c=0,\; b\neq 0$.}
We now turn to the complementary case $c=0$, where the invariant surface is $F_4^b=0$ (Figure \ref{fig:inv-surfaces-bc0}(b)-(c) show the related surface). In this case we analyze the dynamics of the differential system restricted to this surface, which is listed in Table~\ref{tab1}.

Under these assumptions, the differential system~\eqref{ec1} reduces to
\begin{equation}\label{ecf4c0}
 \dot{x}=-y, \qquad
 \dot{y}=z, \qquad
 \dot{z}= \frac{y^2}{2}+xz-b.
\end{equation}
This differential system has no finite equilibrium points. The restriction of the differential system to the invariant surface $S=\{F_4^b=0\}$ simplifies to
\[
\dot{x}=-y, \qquad \dot{y}=z, \qquad \dot{z}=0,
\]
having the flow
\[
\varphi(t,(x_0,y_0,z_0))=
\left(
-\frac{z_0t^2}{2}-y_0t+x_0,\;
z_0t+y_0,\;
z_0
\right).
\]
Thus, the orbits on $S$ are curves obtained as intersections of $S$ with
horizontal planes $z=\mathrm{constant}$.
In the compactified space, the solution is again defined by the differential system \eqref{comp-flow}, and the invariant surface in the Poincar\'e ball is given by
\[
S=\{(y_1,y_2,y_3)\in \mathbb{R}^3:\ \bar{F}_4^b(y_1,y_2,y_3)=0
\ \wedge\ y_1^2+y_2^2+y_3^2\leq 1\},
\]
where $\bar{F}_4^b$ denotes the compactified expression of $F_4^b$,
\[
\bar{F}_4^b(y_1,y_2,y_3)
=2y_1y_3+y_2^2+2b\left(y_1^2+y_2^2+y_3^2-1\right).
\]

Using the explicit expression of the flow on $S$, it is straightforward to verify that
\[
\lim_{t\to\pm\infty}\Phi(t)
= -\operatorname{sgn}(z_0)(1,0,0),
\qquad z_0 \neq 0.
\]
Initial conditions with $z_0 = 0$ remain in $S$ if and only if $b > 0$. In this case, $y_0 = \pm \sqrt{2b}$, and one readily verifies that
\[
\lim_{t\to\pm\infty}\Phi(t)
= \mp \operatorname{sgn}(y_0)(1,0,0).
\]

The corresponding orbits on $S$ are shown in Figure~\ref{curv_int}(b) and (c). Finally, since the above limits do not depend on $b$, the case $b=c=0$ follows directly, and the corresponding solutions on $S$ are shown in Figure~\ref{curv_int}(d). The dynamics at infinity was described in Section~\ref{sinfinito}.

\section*{Data Availability Statement}

No datasets were generated or analyzed during the current study. Some symbolic computations and algebraic manipulations were carried out using Mathematica.

\section*{Acknowledgements}

The second author is partially supported by the Agencia Estatal de Investigaci\'on of Spain grant PID2022-136613NB-100. 
The third author is partially supported by Anid Fondecyt Iniciaci\'on F11230544.
The first and third authors are partially supported by VRIP-UBB GI2310532. 

\bibliographystyle{siamplain}

\end{document}